\documentclass[11pt]{amsart}
\usepackage[margin=1.15in]{geometry}
\usepackage{amsmath,amssymb,amsthm,mathtools}
\usepackage{tikz}
\usepackage{placeins}
\usepackage[hidelinks]{hyperref}
\newtheorem{theorem}{Theorem}[section]
\newtheorem{proposition}[theorem]{Proposition}
\newtheorem{lemma}[theorem]{Lemma}
\newtheorem{corollary}[theorem]{Corollary}
\theoremstyle{remark}
\newcommand{\Av}{\operatorname{Av}}
\newcommand{\M}{\mathcal M}
\title[Stanley--Wilf limits and weighted matrix enumeration]{A quadratic bound for Stanley--Wilf limits and weighted enumeration of pattern-avoiding matrices}
\author{Reza Rastegar}
\date{December 23, 2026}
\subjclass[2020]{05A05, 05A16, 05D05}
\keywords{Permutation patterns, Stanley--Wilf limit, F\"uredi--Hajnal limit, weighted enumeration, Poissonization, block contraction}
\begin{document}
\begin{abstract}
By conditioning a planar Poisson process on pattern avoidance, we prove that the Stanley--Wilf limit $L(\pi)$ and the F\"uredi--Hajnal limit $c_\pi$ satisfy $L(\pi)<2.456c_\pi^2$ for every permutation pattern $\pi$ of length at least two, improving the previous quadratic bounds. To study the relation between these limits, we count square binary matrices avoiding $\pi$, assigning a factor of $w>0$ to each one. The limiting normalized logarithm of the total weight, which we call the pressure, is asymptotic to $2\sqrt{L(\pi)w}$ as $w\downarrow0$ and to $c_\pi\log w$ as $w\to\infty$. For patterns with an internal singleton summand in a direct- or skew-sum decomposition, an additive identity for the pressure yields the classical identities for both limits. The pressure also determines, by convex duality, the exponential growth rates of the counts of matrices within a prescribed linear shortfall of the asymptotic extremal bound.
\end{abstract}
\maketitle

\section{Introduction}
The Stanley--Wilf limit characterizes the exponential growth rate of permutations avoiding a fixed pattern \cite{Arratia}, while the F\"uredi--Hajnal limit characterizes the asymptotic linear growth of the maximum number of ones in binary matrices avoiding the corresponding permutation matrix \cite{FH}. The relationship between these two quantities played a central role in the resolution of the Stanley--Wilf conjecture by Marcus and Tardos \cite{MT}.

For each positive integer $n$, let $S_n$ denote the symmetric group on $\{1,\ldots,n\}$, and let $S_0$ consist of the empty permutation. A permutation $\sigma\in S_n$ contains a pattern $\pi\in S_k$, with $k\ge1$, if there exist indices $1\le i_1<\cdots<i_k\le n$ such that
\[
 \sigma(i_a)<\sigma(i_b)\quad\Longleftrightarrow\quad\pi(a)<\pi(b)
 \qquad(1\le a,b\le k).
\]
Otherwise $\sigma$ avoids $\pi$. We write $\Av_n(\pi):=\{\sigma\in S_n\mid\sigma\text{ avoids }\pi\}$. For background on permutation classes and their growth rates, we refer to Vatter \cite{Vatter}.

The permutation matrix $P_\pi$ associated with $\pi\in S_k$ is the $k\times k$ binary matrix with a one in position $(i,\pi(i))$ for each $1\le i\le k$ and zeros elsewhere. More generally, an $m\times n$ binary matrix $M$ contains an $a\times b$ binary matrix $P$ if there exist row indices $1\le r_1<\cdots<r_a\le m$ and column indices $1\le s_1<\cdots<s_b\le n$ such that
\[
 M_{r_i,s_j}=1\qquad\text{whenever }P_{i,j}=1.
\]
Otherwise $M$ avoids $P$. This is the usual non-induced notion of matrix containment \cite{FH,MT}, in which entries corresponding to zeros of $P$ are unrestricted. In particular, we say that $M$ avoids $\pi$ if it avoids $P_\pi$. With the above definition, $P_\sigma$ contains $P_\pi$ if and only if $\sigma$ contains $\pi$.

For nonnegative integers $m,n$ and a nonempty permutation $\pi$, write $\M_{m,n}(\pi)$ for the set of $m\times n$ binary matrices avoiding $\pi$. A rectangle with either dimension zero has a unique empty matrix. For a binary matrix $M$, write $|M|$ for the number of ones in $M$. If $\alpha$ is contained in $\beta$, then $\Av_n(\alpha)\subseteq\Av_n(\beta)$ and $\M_{m,n}(\alpha)\subseteq\M_{m,n}(\beta)$, by transitivity of containment. For $\pi\in S_k$ with $k\ge2$ and $n\ge1$, put
\[
 f_\pi(n):=\max_{M\in\M_{n,n}(\pi)}|M|.
\]
We write the Stanley--Wilf and F\"uredi--Hajnal limits, respectively, as
\begin{equation}\label{eq:limits}
 L(\pi):=\lim_{n\to\infty}|\Av_n(\pi)|^{1/n},\qquad
 c_\pi:=\lim_{n\to\infty}\frac{f_\pi(n)}{n}.
\end{equation}

Whenever $\alpha$ is contained in $\beta$ and both have length at least two, the preceding inclusions imply $L(\alpha)\le L(\beta)$ and $c_\alpha\le c_\beta$. The existence of $L(\pi)$ follows from the supermultiplicativity established by Arratia \cite{Arratia}. The existence of $c_\pi$ follows similarly from superadditivity of $f_\pi(n)$ \cite{PachTardos}, as recalled in Section~\ref{sec:prelim}. Marcus and Tardos \cite{MT} established that $f_\pi(n)=O(n)$ for every fixed permutation pattern $\pi$, thereby proving the F\"uredi--Hajnal conjecture. Combined with the reduction of Klazar \cite{Klazar}, which builds on the counting method of Alon and Friedgut \cite{AlonFriedgut}, this establishes the finiteness of $L(\pi)$ and resolves the Stanley--Wilf conjecture. Here we ask how sharply the Stanley--Wilf limit can be bounded in terms of the F\"uredi--Hajnal limit. More precisely, we seek the optimal universal coefficient
\[
 C_*:=\sup_{k\ge2,\ \pi\in S_k}\frac{L(\pi)}{c_\pi^2}.
\]
The classical formulas for monotone patterns give $L(12\cdots k)=(k-1)^2$ and $c_{12\cdots k}=2(k-1)$ (see \cite{Regev,FH,BrualdiCao}), so $C_*\ge1/4$. Determining $C_*$ remains open. Cibulka \cite{Cibulka} proved $L(\pi)\le 2.88c_\pi^2$. More recently, Omar \cite{Omar} obtained
\begin{equation}\label{eq:omar}
 L(\pi)\le F_{\mathrm O}(c_\pi)c_\pi^2,\qquad
 F_{\mathrm O}(c):=\inf_{t\in\mathbb Z_{>0}}\frac{(t!)^{1/t}15^{c/t}}{c},
\end{equation}
where $F_{\mathrm O}$ is defined for $c>0$ and $F_{\mathrm O}(c)=\log 15+o(1)$ as $c\to\infty$. The comparison in the opposite direction is also polynomial. Cibulka and Kyn\v{c}l \cite{CibulkaKyncl} improved Cibulka's reverse bound to $c_\pi=O(L(\pi)^{11/4}\log L(\pi))$ as $L(\pi)\to\infty$. A different question concerns the growth of these limits as the length of the forbidden pattern increases. Fox \cite{Fox} showed that the Stanley--Wilf limit is not bounded by a quadratic function of the pattern length for typical patterns, and subsequent upper bounds for typical patterns were obtained by Cibulka and Kyn\v{c}l \cite{CibulkaKyncl} and Geneson \cite{Geneson}. In a subsequent preprint, Geneson \cite{GenesonMax} establishes that the maximum of each limit over patterns of length $k$ is $\exp(k^{1/2+o(1)})$ and that the same asymptotic form holds with probability tending to one for a uniformly chosen pattern of length $k$.

These estimates describe the growth of the two limits with $k$, but do not directly control the ratio $L(\pi)/c_\pi^2$ uniformly over all patterns. To obtain a sharper bound on this ratio, we use a planar Poisson representation that relates permutation avoidance to the extremal problem for binary matrices. This yields the following improvement of the upper bound on $C_*$.

\begin{theorem}\label{thm:main}
For every permutation $\pi$ of length at least two,
\begin{equation}\label{eq:main}
 L(\pi)\le K_{\mathrm P}c_\pi^2<2.456c_\pi^2,
 \qquad K_{\mathrm P}:=\inf_{x>0}\frac{x}{(1-e^{-x})^2}.
\end{equation}
\end{theorem}

The coefficient $K_{\mathrm P}\approx 2.455407482$ improves Cibulka's universal coefficient of $2.88$. It also improves Omar's bound for every value of $c_\pi$, not merely asymptotically. Indeed, using $t!\ge(t/e)^t$ and setting $x=t/c$, we obtain, for every $c>0$,
\[
 F_{\mathrm O}(c)\ge\inf_{x>0}\frac{x}{e}\exp\left(\frac{\log 15}{x}\right)=\log 15>K_{\mathrm P}.
\]
The planar Poisson representation of uniform permutations is familiar from the study of increasing subsequences (see Aldous and Diaconis \cite{AldousDiaconis} and the Poissonization in Baik, Deift and Johansson \cite{BDJ}). For an integer $n\ge1$ and $x>0$, we use a unit-intensity Poisson point process in a square partitioned into $n^2$ cells of area $x$. Conditional on the total number of points, the induced permutation is uniform. We show that, conditional on avoidance of $\pi$, the expected total number of points is asymptotic to $n\sqrt{xL(\pi)}$ as $n\to\infty$. The occupied-cell matrix avoids $\pi$, so at most $c_\pi n$ cells are occupied. Using the fact that deletion preserves avoidance, we bound the conditional mean count in each occupied cell by $x/(1-e^{-x})$. Optimizing over $x$ gives \eqref{eq:main}.

The reductions from permutation enumeration to matrix extremal theory use counts of pattern-avoiding binary matrices \cite{Klazar,Cibulka,Omar}. These matrices include both the permutation matrices counted by $|\Av_n(\pi)|$ and the matrices attaining $f_\pi(n)$. To study the two limits within the same enumeration, we introduce a parameter $w>0$ and assign a weight $w^{|M|}$ to each avoiding matrix $M$.

For a permutation $\pi$ of length at least two and nonnegative integers $m,n$, put
\begin{equation}\label{eq:pressure}
 Z_{m,n}(\pi;w):=\sum_{M\in\M_{m,n}(\pi)}w^{|M|},\qquad
 p_\pi(w):=\lim_{n\to\infty}\frac1n\log Z_{n,n}(\pi;w).
\end{equation}
We call $Z_{m,n}(\pi;w)$ the weighted enumerator (or partition function) and refer to its limiting normalized logarithm $p_\pi(w)$ as the pressure. At $w=1$, the partition function counts all avoiding binary matrices, as in the reduction of Klazar \cite{Klazar} and its quantitative refinements \cite{Cibulka,Omar}. For every $w>0$, we establish existence and finiteness of the pressure using supermultiplicativity of the weighted enumerator and an exponential counting bound derived from the linear extremal bound of Marcus and Tardos \cite{MT}.

For $0<w<1$, the weight of a matrix decreases with its number of ones. In this regime, partial permutation matrices, which have at most one nonzero entry in each row and column, are of particular interest. By deleting their empty rows and columns, we obtain avoiding permutations of lengths at most $n$ from the $n\times n$ matrices. For $w>1$, matrices with more ones receive greater weight, suggesting a connection with the extremal function $f_\pi(n)$. We ask whether the behavior of the pressure as $w\downarrow0$ and $w\to\infty$ determines $L(\pi)$ and $c_\pi$, respectively.

Our use of weights is related to the notion of weak avoidance developed by Mansour, Rastegar and Roitershtein \cite{MRR}, where occurrences of a prescribed pattern in words and permutations are penalized rather than forbidden. Here we retain the avoidance constraint and assign weights according to the number of ones in the matrix.

To relate the pressure to the two classical limits, we use the block contraction underlying earlier reductions from matrix extremal theory to permutation enumeration \cite{Klazar,MT,Cibulka,Omar}. For integers $b\ge2$ and $n\ge1$, we partition a $bn\times bn$ binary matrix into an $n\times n$ array of $b\times b$ blocks and replace each block by a one if it contains at least one one, and by a zero otherwise. Since any occurrence of $\pi$ in the contracted matrix gives an occurrence in the original matrix, this operation preserves avoidance. The total weight of all nonempty fillings of a block is $(1+w)^{b^2}-1$. Combining this observation with bounds on partial permutation matrices and the extremal function, we obtain, for every integer $b\ge2$ and $w>0$,
\begin{equation}\label{eq:introbridge}
 2\sqrt{L(\pi)\log(1+w)}\le p_\pi(w)
 \le\frac{c_\pi}{b-1}\log\left(\frac{(1+w)^{b^2}-1}{w}\right).
\end{equation}
We prove these inequalities in Proposition~\ref{prop:bridge}. In the lower bound, we let the block size grow while reducing the weight on each entry. For the upper bound, we contract at a fixed scale and apply the extremal bound.

The lower bound in \eqref{eq:introbridge} is asymptotically sharp as $w\downarrow0$. At large weights the extremal limit determines the leading term.
\begin{theorem}\label{thm:endpoints}
For every permutation $\pi$ of length at least two, as $w\downarrow0$,
\begin{equation}\label{eq:dilute}
 p_\pi(w)=2\log(1+\sqrt{L(\pi)w})+O_\pi(w^{2/3}).
\end{equation}
As $w\to\infty$, $p_\pi(w)=c_\pi\log w+O_\pi(1)$. In particular,
\begin{equation}\label{eq:recover}
 L(\pi)=\frac14\lim_{w\downarrow0}\frac{p_\pi(w)^2}{w},\qquad
 c_\pi=\lim_{w\to\infty}\frac{p_\pi(w)}{\log w}.
\end{equation}
\end{theorem}

To prove the small-weight assertion, we associate with each avoiding matrix a bipartite graph whose vertices represent its rows and columns and whose edges correspond to its ones. The single-edge components form a partial permutation matrix and give the leading term in \eqref{eq:dilute}. Each of the remaining components containing edges has at most three halves as many vertices as edges. This bounds the number of rows and columns occupied by the remaining components in terms of their number of ones and yields the error term in \eqref{eq:dilute}. For the large-weight assertion, we instead compare the weight of all avoiding matrices with the total weight of the subsets of the ones in an extremal matrix. We give the proof of Theorem~\ref{thm:endpoints} in Section~\ref{sec:dilute}.

We now study how the pressure behaves under direct and skew sums of permutation patterns.

Let $\alpha\in S_a$ and $\beta\in S_b$ be permutations of positive lengths $a$ and $b$, respectively. Following the standard terminology for permutation classes \cite{AlbertAtkinson,Vatter}, we define their direct sum and skew sum by
\[
\begin{aligned}
 \alpha\oplus\beta&:=(\alpha(1),\ldots,\alpha(a),a+\beta(1),\ldots,a+\beta(b)),\\
 \alpha\ominus\beta&:=(b+\alpha(1),\ldots,b+\alpha(a),\beta(1),\ldots,\beta(b)).
\end{aligned}
\]
Both are permutations of length $a+b$. We write $1$ for the unique permutation of length one. We call a singleton summand internal if there are nonempty summands on both sides in one of these decompositions.

The decomposition of permutation classes into merges has been used to bound and compute their growth rates \cite{CJS,JelinekValtr,APV}. For a pattern of the form $\alpha\oplus1\oplus\beta$, B\'ona \cite[Theorem~4.2]{BonaRecords} obtained an exact identity expressing the square root of its Stanley--Wilf limit as the sum of the corresponding quantities for $\alpha\oplus1$ and $1\oplus\beta$. Albert, Pantone and Vatter \cite{APV} recovered this result using staircase constructions. An analogous additive identity for the F\"uredi--Hajnal limit follows from the overlapping direct-sum bounds of Cibulka \cite[Claim~1.18]{CibulkaThesis} and the construction of Keszegh \cite{Keszegh}. These identities raise the question of whether the pressure itself is additive under the same decomposition of the forbidden pattern for every $w>0$. We prove this by bounding the partition function for $\alpha\oplus1\oplus\beta$ in terms of those for $\alpha\oplus1$ and $1\oplus\beta$. The upper and lower bounds yield the same pressure upon taking the limit in \eqref{eq:pressure}.

\begin{theorem}\label{thm:separator}
Let $\alpha$ and $\beta$ be nonempty permutations and put $\pi:=\alpha\oplus1\oplus\beta$, $\pi_L:=\alpha\oplus1$ and $\pi_R:=1\oplus\beta$. For every $w>0$,
\begin{equation}\label{eq:separator}
 p_\pi(w)=p_{\pi_L}(w)+p_{\pi_R}(w).
\end{equation}
Moreover,
\begin{align*}
 \sqrt{L(\pi)}&=\sqrt{L(\pi_L)}+\sqrt{L(\pi_R)},\\
 c_\pi&=c_{\pi_L}+c_{\pi_R}.
\end{align*}
The corresponding identities hold with $\oplus$ replaced throughout by $\ominus$.
\end{theorem}

Applying the small- and large-weight limits in \eqref{eq:recover} to the pressure identity \eqref{eq:separator}, we obtain the known additive identities for $\sqrt{L(\pi)}$ and $c_\pi$, respectively. In particular,
\[
 \frac{L(\pi)}{c_\pi^2}\le
 \max\left\{\frac{L(\pi_L)}{c_{\pi_L}^2},\frac{L(\pi_R)}{c_{\pi_R}^2}\right\}.
\]
Since both subpatterns are strictly shorter than $\pi$, iteration shows that the supremum of the quadratic ratio is unchanged if we restrict to patterns without an internal singleton summand in either orientation. An overlap along a decreasing pair gives a one-sided pressure bound, which can be strict.

For each integer $k\ge1$, put $\iota_k:=(1,\ldots,k)$ and $\delta_k:=(k,\ldots,1)$ for the increasing and decreasing permutations of length $k$, respectively. The additive identity reduces the computation of their pressure to the case of length two. In Section~\ref{sec:mono} we show that for $k\ge2$ and $w>0$,
\[
 p_{\iota_k}(w)=p_{\delta_k}(w)
 =2(k-1)\log\bigl(1+w+\sqrt{w(1+w)}\bigr).
\]
By Theorem~\ref{thm:endpoints}, this recovers the classical values $L(\iota_k)=(k-1)^2$ and $c_{\iota_k}=2(k-1)$ (see \cite{Regev,FH,BrualdiCao}). The finite monotone-pattern enumerator is also determined by classical Hilbert-series formulas for determinantal rings \cite{HerzogTrung,ConcaHerzog}, as discussed in Section~\ref{sec:mono}. The known weighted equinumeration of binary matrices avoiding patterns of length three \cite{deMier,CibulkaThesis} implies that their common pressure is given by the same formula with $k=3$.

The explicit pressure formula above motivates studying the large-weight behavior for general patterns beyond the leading term $c_\pi\log w$ identified in Theorem~\ref{thm:endpoints}. While $c_\pi$ determines the maximum number of ones to first order, it does not tell us how many avoiding matrices have nearly that number of ones. For monotone forbidden patterns, the structure of matrices attaining the finite extremal bound has been studied by Brualdi and Cao \cite{BrualdiCao}, and their enumeration by Eu and Lee \cite{EuLee}. For a general forbidden permutation, we ask whether the number of matrices within a prescribed linear shortfall of the asymptotic extremal bound has a well-defined exponential growth rate and whether this rate can be recovered from the pressure. The near-extremal count need not agree with the count of exact extremizers, and the asymptotic extremal bound need not be attained at any finite size. For a fixed pattern $\pi$ of length at least two, $n\ge1$ and $\varepsilon>0$, put
\[
 T_{\pi,n}(\varepsilon):=\bigl|\{M\in\M_{n,n}(\pi)\mid |M|\ge(c_\pi-\varepsilon)n\}\bigr|,
\]
and set $h_\pi(t):=p_\pi(e^t)-c_\pi t$ for $t\ge0$.

\begin{theorem}[Near-extremal counts and pressure]\label{thm:near-extremal}
Fix a permutation $\pi$ of length at least two. For each $\varepsilon>0$, the count $T_{\pi,n}(\varepsilon)$ is positive for all sufficiently large $n$ and the limit
\[
 s_\pi(\varepsilon):=\lim_{n\to\infty}\frac{\log T_{\pi,n}(\varepsilon)}{n}
\]
exists. It equals $\sup\{n^{-1}\log T_{\pi,n}(\varepsilon)\mid n\ge1,\ T_{\pi,n}(\varepsilon)>0\}$. The function $s_\pi$ is nondecreasing and concave on $(0,\infty)$, and
\begin{align}
 h_\pi(t)&=\sup_{\varepsilon>0}\{s_\pi(\varepsilon)-t\varepsilon\},
      && t\ge0,\label{eq:pressure-from-counts}\\
 s_\pi(\varepsilon)&=\inf_{t\ge0}\{h_\pi(t)+t\varepsilon\},
      && \varepsilon>0.\label{eq:counts-from-pressure}
\end{align}
In particular,
\begin{equation}\label{eq:dense-intercept}
 \lim_{w\to\infty}\bigl(p_\pi(w)-c_\pi\log w\bigr)
 =\lim_{\varepsilon\downarrow0}s_\pi(\varepsilon).
\end{equation}
\end{theorem}

We thus have a Legendre--Fenchel duality for cumulative counts rather than counts at an exact number of ones (cf.~\cite{DemboZeitouni,Touchette}). The pressure at weights at least one determines the growth rate at every positive shortfall as well as the extremal density. For instance, evaluating the monotone-pattern formula at $w=1$ and using \eqref{eq:dense-intercept} at large weights gives, for $k\ge2$,
\begin{align*}
 \lim_{n\to\infty}|\M_{n,n}(\iota_k)|^{1/n}&=(2+\sqrt2)^{2(k-1)},\\
 \lim_{\varepsilon\downarrow0}s_{\iota_k}(\varepsilon)&=(k-1)\log4.
\end{align*}
The second identity follows from $1+w+\sqrt{w(1+w)}\sim2w$ as $w\to\infty$. Equivalently, the limiting exponential growth factor for the cumulative near-extremal count is $4^{k-1}$ as the shortfall tends to zero after the matrix size tends to infinity. Both formulas also hold for decreasing patterns and, with $k=3$, for all patterns of length three. At an arbitrary fixed positive weight, the derivative of the pressure with respect to the logarithm of the weight identifies the limiting number of ones per row in probability wherever the derivative exists.

Returning to the comparison between $L(\pi)$ and $c_\pi$, we recall that in the proof of Theorem~\ref{thm:main} we bound the conditional mean count in each occupied cell separately. In Section~\ref{sec:orders}, we refine this estimate by using restrictions that avoidance imposes on points in different cells. In particular, avoidance may force every point in one cell to precede every point in another cell along their common coordinate in a grid row or column. A different restriction arises for patterns formed by replacing each entry of a permutation $\sigma$ by a copy of a fixed permutation $\beta$ (a uniform inflation). In the Poisson grid, marking precisely those cells containing $\beta$ gives a $\sigma$-avoiding binary matrix whenever the point configuration avoids the inflated pattern. In Section~\ref{sec:inflation}, we use this restriction together with the pressure to obtain further upper bounds on $L(\pi)$.

In Section~\ref{sec:prelim} we establish preliminary results on weighted enumeration and block contraction. We prove Theorem~\ref{thm:main} by Poissonization in Section~\ref{sec:poisson} and study the pressure and near-extremal counts in Section~\ref{sec:bound}. In Section~\ref{sec:decomposition} we derive the decomposition identities and inequalities and compute the pressure for monotone patterns and patterns of length three. Section~\ref{sec:structure} treats forced orders and permutation inflations. In Section~\ref{sec:optimal} we discuss further questions about the quadratic coefficient, the pressure, and exact extremizers. The appendix contains the ordered-cell coupling argument.

\section{Preliminaries and weighted contraction}\label{sec:prelim}
Throughout Sections~\ref{sec:prelim}--\ref{sec:bound}, we fix a forbidden pattern $\pi\in S_k$ with $k\ge2$, unless otherwise specified. A permutation is sum-decomposable if it has a nontrivial direct-sum decomposition, and skew-decomposable if it has a nontrivial skew-sum decomposition. A permutation of length at least two cannot have both kinds of decomposition. A direct-sum cut forces the value of the first entry to be smaller than that of the last, whereas a skew-sum cut forces the opposite. For a fixed forbidden pattern $\pi$, we can therefore concatenate two avoiding permutations by taking either their direct sum or their skew sum, choosing an orientation in which $\pi$ is indecomposable. On square binary matrices this puts the two matrices in blocks along the index diagonal or antidiagonal and fills the other blocks with zeros. Any occurrence meeting both blocks would give the corresponding nontrivial decomposition of $\pi$. We use the chosen orientation in all concatenations below.

We use the abbreviations $a_n:=|\Av_n(\pi)|$ for $n\ge0$, $Z_n(w):=Z_{n,n}(\pi;w)$ for $n\ge0$ and $w>0$, and $f(n):=f_\pi(n)$ for $n\ge1$. Since the empty permutation and the empty matrix both avoid $\pi$, we have $a_0=Z_0(w)=1$. For positive integers $m,n$, concatenation gives
\begin{equation}\label{eq:super}
 a_{m+n}\ge a_ma_n,\quad f(m+n)\ge f(m)+f(n),\quad
 Z_{m+n}(w)\ge Z_m(w)Z_n(w).
\end{equation}
Thus Fekete's Lemma applies to all three sequences (to the logarithms for the multiplicative sequences). In particular $f(n)\le c_\pi n$, and, once finiteness is established, $a_n\le L(\pi)^n$. For each $n\ge1$, at least one of the increasing and decreasing permutations of length $n$ avoids $\pi$, and a binary matrix with one full row avoids $\pi$ because $k\ge2$. Consequently $L(\pi)\ge1$ and $c_\pi\ge1$.

We now give the weighted form of the block contraction described in the introduction. For integers $b\ge2$ and $n\ge1$, let $B$ be the $n\times n$ matrix obtained by contracting the $b\times b$ blocks of a $bn\times bn$ binary matrix. For any positive integer $b$ and $w>0$, put
\[
 \Phi_b(w):=(1+w)^{b^2}-1.
\]
Thus $\Phi_b(w)$ is the total weight of the possible fillings of each occupied block of $B$. We use this to compare weighted counts at the two matrix sizes.

\begin{lemma}[Weighted contraction]\label{lem:contract}
For every $n\ge1$, integer $b\ge2$ and $w>0$,
\begin{equation}\label{eq:contract}
 Z_{bn}(w)\le Z_n(\Phi_b(w)).
\end{equation}
\end{lemma}
\begin{proof}[Proof of Lemma~\ref{lem:contract}]
If the contraction contains $\pi$, the $k$ occupied blocks witnessing that occurrence belong to distinct ordered block rows and distinct ordered block columns. Choosing one occupied entry from each of these blocks gives an occurrence in the original matrix. Thus contraction preserves avoidance.

For a fixed contracted matrix $B$, the total weight of all original binary matrices that contract to $B$, without imposing avoidance, is $\Phi_b(w)^{|B|}$. Indeed, a zero block has a unique filling of weight one, whereas each nonzero block can be filled with any nonempty subset of its $b^2$ cells. Summing over avoiding contractions proves \eqref{eq:contract}.
\end{proof}

At unit weight, the contraction gives the exponential counting bound needed for the pressure limit. By the Marcus--Tardos Theorem, $c:=c_\pi$ is finite. Taking $w=1$ and $b=2$ in Lemma~\ref{lem:contract} and using $|B|\le cn$ gives
\[
 Z_{2n}(1)\le15^{cn}Z_n(1).
\]
Since $k\ge2$, both $1\times1$ binary matrices avoid $\pi$, so $Z_1(1)=2$. Iterating the preceding inequality gives $Z_{2^j}(1)\le 2\cdot15^{c(2^j-1)}$ for $j\ge0$. Padding with zero rows and columns preserves avoidance and gives an injection into the square matrices of side $2^j$, where $j$ is the least nonnegative integer with $2^j\ge n$. Since $2^j<2n$, we obtain $Z_n(1)\le B_\pi^n$ with, for example, $B_\pi:=2\cdot15^{2c}$. This also shows that $L(\pi)$ is finite, since each avoiding permutation gives an avoiding binary matrix. For $w>0$,
\[
 1\le Z_n(w)\le Z_n(1)\max(1,w)^{cn}.
\]
Together with \eqref{eq:super}, this establishes the existence and finiteness of $p_\pi(w)$ for all positive $w$. Taking logarithms in \eqref{eq:contract}, dividing by $n$, and applying the pressure limits at side lengths $n$ and $bn$ gives
\begin{equation}\label{eq:pc}
 b p_\pi(w)\le p_\pi(\Phi_b(w)).
\end{equation}
For nonnegative integers $u,v$, padding an avoiding $u\times v$ rectangle with zeros to a square of side $\max(u,v)$ gives an injective map that preserves avoidance. Hence
\begin{equation}\label{eq:rect}
 |\M_{u,v}(\pi)|\le B_\pi^{u+v}\qquad(u,v\ge0),
\end{equation}
with the same constant $B_\pi$.

\section{Poissonization and the quadratic bound}\label{sec:poisson}
We use the planar representation of permutations described in \cite[Section~2.1]{AldousDiaconis}. For $R>0$, let $\Xi_R$ be a Poisson point process of unit intensity on $[0,R)^2$. Write $\mathbb P$ and $\mathbb E$ for its unconditioned law and expectation (with $R$ understood). Almost surely, the points have distinct first coordinates and distinct second coordinates. We define the induced permutation by ordering the points by their first coordinate and reading off the ranks of their second coordinates, allowing the empty permutation. Put $N_R:=|\Xi_R|$. Conditional on $N_R=r$, the points, in a random labeling, are independent and uniform in the square; see \cite[Chapter~3]{LastPenrose} for the conditional binomial process representation. The coordinate orders are independent uniform orders of the $r$ labels, so the induced permutation is uniform on $S_r$.

Let $A_R$ denote the event that the induced permutation avoids $\pi$. Put $\mathbb P_R:=\mathbb P(\cdot\mid A_R)$ and write $\mathbb E_R$ for the corresponding expectation. The event $A_R$ has positive probability, since it contains the empty configuration. An event on finite point configurations is called decreasing under inclusion if it is preserved by deleting points; in particular, $A_R$ is decreasing.

When $R=n\sqrt{x}$ for an integer $n\ge1$ and $x>0$, we partition the square into an $n\times n$ grid of half-open cells of area $x$. Row indices increase with the first coordinate, drawn vertically upward, and column indices increase with the second, drawn horizontally to the right. We identify each grid cell $v$ with its row and column index pair when indexing a matrix. For such a cell put $N_v:=|\Xi_R\cap v|$. We define the random binary matrix $\mathsf M_{R,n}$ by $(\mathsf M_{R,n})_v:=\mathbf1_{\{N_v>0\}}$, where $\mathbf1_E$ denotes the indicator of an event $E$. Under $\mathbb P$, these cell counts are independent Poisson random variables of mean $x$.

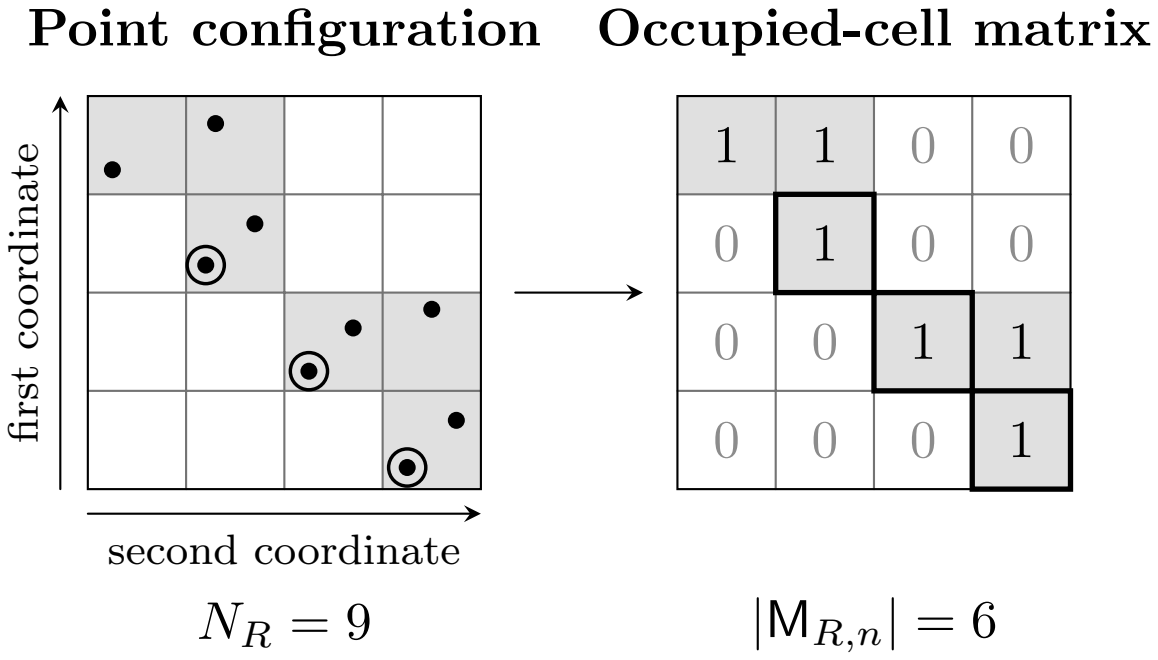
\begin{figure}[htbp]
\centering
\begin{tikzpicture}[x=.65cm,y=.65cm,>=stealth,every node/.style={font=\small},line cap=round]
  \node[font=\small\bfseries] at (2,4.65) {Point configuration};
  \node[font=\small\bfseries] at (8,4.65) {Occupied-cell matrix};
  \foreach \c/\r in {3/0,2/1,3/1,1/2,0/3,1/3}{
    \fill[black!12] (\c,\r) rectangle ++(1,1);
    \fill[black!12] ({6+\c},\r) rectangle ++(1,1);
  }
  \foreach \i in {1,2,3}{
    \draw[black!55,thin] (\i,0)--(\i,4) (0,\i)--(4,\i);
    \draw[black!55,thin] ({6+\i},0)--({6+\i},4) (6,\i)--(10,\i);
  }
  \draw (0,0) rectangle (4,4);
  \draw (6,0) rectangle (10,4);
  \foreach \a/\b in {3.25/.22,3.75/.70,2.25/1.20,2.70/1.64,3.50/1.83,1.20/2.28,1.70/2.70,.25/3.25,1.30/3.72}{\fill (\a,\b) circle[radius=1.6pt];}
  \foreach \r in {0,...,3}{\foreach \c in {0,...,3}{\node[black!45] at ({6.5+\c},{.5+\r}) {$0$};}}
  \foreach \c/\r in {3/0,2/1,3/1,1/2,0/3,1/3}{\node[fill=black!12,inner sep=1pt] at ({6.5+\c},{.5+\r}) {$1$};}
  \foreach \a/\b in {3.25/.22,2.25/1.20,1.20/2.28}{\draw[line width=.65pt] (\a,\b) circle[radius=3.5pt];}
  \foreach \c/\r in {3/0,2/1,1/2}{\draw[line width=1pt] ({6+\c},\r) rectangle ++(1,1);}
  \draw[->] (4.35,2) -- (5.65,2);
  \draw[->,thin] (0,-.25) -- (4,-.25) node[midway,below,font=\scriptsize] {second coordinate};
  \draw[->,thin] (-.28,0) -- (-.28,4);
  \node[rotate=90,font=\scriptsize] at (-.66,2) {first coordinate};
  \node at (2,-1.38) {$N_R=9$};
  \node at (8,-1.38) {$|\mathsf M_{R,n}|=6$};
\end{tikzpicture}
\caption{A grid with $n=4$. A cell contributes one to $|\mathsf M_{R,n}|$ whenever it contains at least one point. With row indices increasing upward, the three outlined occupied cells form a copy of $321$, and the circled points give the corresponding occurrence in the point configuration.}
\label{fig:poisson-grid}
\end{figure}

Figure~\ref{fig:poisson-grid} illustrates the grid representation and the passage from point counts to binary occupancies. For geometric descriptions and figures, we draw the rows in increasing order from bottom to top and the columns from left to right. We retain the usual row order in displayed numerical arrays.

\FloatBarrier

We first determine the asymptotic mean of the total count under the conditioned law.

\begin{lemma}\label{lem:poismean}
We have
\begin{equation}\label{eq:poismean}
 \lim_{R\to\infty}\frac{\mathbb E_R N_R}{R}=\sqrt{L(\pi)}.
\end{equation}
\end{lemma}
\begin{proof}[Proof of Lemma~\ref{lem:poismean}]
Write $L:=L(\pi)$. Under $\mathbb P$, the total count is Poisson with mean $R^2$, and the induced permutation is uniform given the count. Thus the joint probability of avoidance and exactly $r$ points is $e^{-R^2}a_rR^{2r}/(r!)^2$. For $t\in\mathbb R$, put
\[
 \Lambda_R(t):=\frac1R\log\left(\sum_{r\ge0}\frac{a_rR^{2r}e^{tr}}{(r!)^2}\right).
\]
The series converges by $a_r\le L^r$ and the factorial denominators. The same bound with an extra factor of $r$ shows that the conditional mean $\mathbb E_R N_R$ is finite.

For fixed $t\in\mathbb R$, we put $u:=R\sqrt{Le^t}$. Since $a_r\le L^r$, the sum in $\Lambda_R(t)$ is at most $\sum_{r\ge0}(u^r/r!)^2\le e^{2u}$. For the lower bound, we fix $0<\varepsilon<L$ and $0<\rho<1$, and use $a_r^{1/r}\to L$ to choose an integer $N\ge1$ such that $a_r\ge(L-\varepsilon)^r$ for every $r\ge N$. Put $v:=R\sqrt{(L-\varepsilon)e^t}$. By the Cauchy--Schwarz inequality,
\[
 \sum_{r\ge N}\left(\frac{v^r}{r!}\right)^2
 \ge (1-\rho^2)\left(\sum_{r\ge N}\frac{(\rho v)^r}{r!}\right)^2
 \ge \frac{1-\rho^2}{4}e^{2\rho v}
\]
for all sufficiently large $R$. The first inequality uses $\sum_{r\ge N}\rho^{2r}\le(1-\rho^2)^{-1}$. For the second, the omitted terms of the exponential series form a fixed polynomial in $v$ and hence are eventually at most half of $e^{\rho v}$. The left-hand side is a lower bound for the sum in $\Lambda_R(t)$. Taking logarithms, dividing by $R$, and then letting $R\to\infty$, $\rho\uparrow1$ and $\varepsilon\downarrow0$ in that order yields
\[
 \Lambda_R(t)\longrightarrow 2\sqrt L\,e^{t/2}.
\]

Under the conditioned law, $\Lambda_R(t)-\Lambda_R(0)=R^{-1}\log\mathbb E_R[e^{tN_R}]$. With $\mu_R:=R^{-1}\mathbb E_R[N_R]$, Jensen's inequality gives $t\mu_R\le \Lambda_R(t)-\Lambda_R(0)$. Dividing by $t$, the secant slope is a lower bound on $\mu_R$ when $t<0$ and an upper bound when $t>0$. We first let $R\to\infty$ at each fixed nonzero $t$ and then let $t$ approach zero from both sides. The derivative at zero of $2\sqrt L\,e^{t/2}$ is $\sqrt L$, proving the limit.
\end{proof}

We next use the fact that deletion preserves avoidance to bound the conditional mean count in an occupied cell.
\begin{lemma}[Conditional occupancy]\label{lem:occupancy}
Let $D$ be a measurable subset of $[0,R)^2$ of area $x>0$, and let $N_D:=|\Xi_R\cap D|$. Then
\begin{equation}\label{eq:occupancy}
 \mathbb E_R N_D\le \frac{x}{1-e^{-x}}\,\mathbb P_R(N_D>0).
\end{equation}
More generally, the same inequality holds with the conditional probability and expectation taken with respect to any event of positive probability that is decreasing under inclusion.
\end{lemma}
\begin{proof}[Proof of Lemma~\ref{lem:occupancy}]
Let $A$ be any event of positive probability that is decreasing under inclusion, and put $q_j:=\mathbb P(A\mid N_D=j)$ for $j\ge0$. The process outside $D$ is independent of the process in $D$, and $\mathbb P(N_D=j)>0$ for every $j\ge0$. Keeping the exterior configuration fixed, we couple the configurations with $j$ and $j+1$ points in $D$ by taking successive prefixes of a sequence of independent uniform points in $D$. Since $A$ is decreasing under inclusion, the coupling gives $q_{j+1}\le q_j$.

Bayes' formula gives, for $r\ge0$,
\[
 \mathbb P(N_D=r\mid A)=\frac{e^{-x}}{\mathbb P(A)}\frac{x^r}{r!}q_r.
\]
Let $Y$ have the Poisson distribution of parameter $x$ conditioned to be positive. Let $Y'$ be an independent copy of $Y$, and write $\mathbb E_Y$ and $\mathbb E_{Y,Y'}$ for expectation under the law of $Y$ and the joint law of the independent copies, respectively. Then
\[
 2\operatorname{Cov}(Y,q_Y)
 =\mathbb E_{Y,Y'}[(Y-Y')(q_Y-q_{Y'})]\le0.
\]
Consequently $\mathbb E_Y[Yq_Y]\le\mathbb E_Y[Y]\mathbb E_Y[q_Y]$, where $\mathbb E_Y[Y]=x/(1-e^{-x})$. Multiplying by the common factor $(1-e^{-x})/\mathbb P(A)$, we obtain the stated conditional inequality, which is \eqref{eq:occupancy} when $A=A_R$. This also covers the case in which all $q_r$ with $r\ge1$ vanish. If $\mathbb P(N_D>0\mid A)>0$, the conditional distribution given positive occupancy is obtained from the zero-truncated Poisson law by a nonincreasing likelihood ratio. This is the usual likelihood-ratio comparison \cite{ShakedShanthikumar}; the same covariance argument with any bounded increasing function of $Y$ in place of $Y$ shows that the conditional count given positive occupancy is stochastically dominated by $Y$.
\end{proof}

We now combine the conditional occupancy estimate with the extremal bound.

\begin{proof}[Proof of Theorem~\ref{thm:main}]
Fix $x>0$ and an integer $n\ge1$, and use the grid in the square of side length $R=n\sqrt{x}$. If $\mathsf M_{R,n}$ contains $\pi$, we can select one point from each of the witnessing cells. Since these cells lie in distinct grid rows and columns, the selected points have the relative coordinate orders prescribed by $\pi$. This contradicts avoidance under $\mathbb P_R$. Hence $|\mathsf M_{R,n}|\le f(n)\le c_\pi n$ holds $\mathbb P_R$-almost surely.

We apply Lemma~\ref{lem:occupancy} to every cell and sum. Since $N_R=\sum_v N_v$ and $\sum_v\mathbb P_R(N_v>0)=\mathbb E_R|\mathsf M_{R,n}|$, with both sums over all grid cells, we obtain
\begin{equation}\label{eq:finitepois}
 \mathbb E_R N_R\le \frac{x}{1-e^{-x}}f(n)\le\frac{x}{1-e^{-x}}c_\pi n.
\end{equation}
Divide by $R=n\sqrt{x}$ and let $n\to\infty$. Lemma~\ref{lem:poismean} implies
\[
 \sqrt{L(\pi)}\le \frac{\sqrt{x}}{1-e^{-x}}c_\pi.
\]
Squaring and taking the infimum over $x>0$ gives the first inequality in \eqref{eq:main}.

The function $g(x):=x/(1-e^{-x})^2$, defined for $x>0$, tends to infinity as $x\downarrow0$ (since $1-e^{-x}\sim x$) and as $x\to\infty$. Its derivative has the sign of $e^x-1-2x$. This last function is strictly convex, equals zero at zero, has negative derivative there, and tends to infinity. Thus it has a unique positive zero $x_0=1.256431208\ldots$, which is the unique minimizer of $g$. For the strict numerical bound in \eqref{eq:main}, we take $x=5/4$ and use $e^{5/4}>S:=\sum_{j=0}^7(5/4)^j/j!$. Direct rational arithmetic gives
\[
 K_{\mathrm P}\le g(5/4)<\frac{5}{4(1-S^{-1})^2}<\frac{307}{125}=2.456.
\]
\end{proof}

\section{Bounds and asymptotics for the pressure}\label{sec:bound}
We begin with bounds for the pressure obtained from partial permutation matrices and block contraction. We then prove Theorems~\ref{thm:endpoints} and \ref{thm:near-extremal}.

\subsection{Weighted comparison inequalities}
For a lower bound on $p_\pi$, we restrict the matrix sum to partial permutation matrices. A partial permutation matrix with $r$ ones is determined by its $r$ occupied rows, its $r$ occupied columns, and the permutation of length $r$ obtained by deleting all empty rows and columns. The matrix avoids $\pi$ if and only if this permutation does. There are $\binom{n}{r}^2$ choices of the row and column sets and $a_r$ choices of the permutation. Thus the weighted count of avoiding partial permutation matrices of size $n\times n$ is
\begin{equation}\label{eq:partial}
 Q_n(w):=\sum_{r=0}^n\binom{n}{r}^2 a_r w^r.
\end{equation}

\begin{lemma}\label{lem:partial}
For every $w>0$,
\begin{equation}\label{eq:qpressure}
 \lim_{n\to\infty}\frac1n\log Q_n(w)=2\log(1+\sqrt{L(\pi)w}).
\end{equation}
\end{lemma}
\begin{proof}[Proof of Lemma~\ref{lem:partial}]
For $x>0$, the binomial theorem and the Cauchy--Schwarz inequality applied to the $n+1$ terms $\binom{n}{r} x^{r/2}$ give
\begin{equation}\label{eq:binomial}
 \frac{(1+\sqrt x)^{2n}}{n+1}\le
 \sum_{r=0}^n\binom{n}{r}^2 x^r\le(1+\sqrt x)^{2n}.
\end{equation}
Applying the upper bound in \eqref{eq:binomial} with $x=L(\pi)w$ and using $a_r\le L(\pi)^r$ gives the upper bound in \eqref{eq:qpressure}. For the lower bound, fix $\ell\in(0,L(\pi))$. We have $a_r\ge\ell^r$ for all sufficiently large $r$. Since every $a_r$ is positive, we can choose $C_\ell\in(0,1]$ such that $a_r\ge C_\ell\ell^r$ for every $r$. We apply the lower bound in \eqref{eq:binomial} with $x=\ell w$. The factor $C_\ell/(n+1)$ contributes nothing to the limit of the normalized logarithm. Letting $\ell\uparrow L(\pi)$ gives the result.
\end{proof}

We strengthen the lower bound on the pressure by combining Lemma~\ref{lem:partial} with contraction.

\begin{proposition}\label{prop:bridge}
For all $w>0$ and every integer $b\ge2$, the two inequalities in \eqref{eq:introbridge} hold.
\end{proposition}
\begin{proof}[Proof of Proposition~\ref{prop:bridge}]
Write $L:=L(\pi)$ and $c:=c_\pi$. Since $Q_n(u)\le Z_n(u)$ for every $u>0$, Lemma~\ref{lem:partial} gives
\begin{equation}\label{eq:partiallower}
 p_\pi(u)\ge2\log(1+\sqrt{Lu}).
\end{equation}
Fix $w>0$. For each integer $d\ge2$, we set $u_d:=(1+w)^{1/d^2}-1$. By \eqref{eq:pc} and \eqref{eq:partiallower},
\[
 p_\pi(w)\ge d p_\pi(u_d)\ge2d\log(1+\sqrt{Lu_d}).
\]
Since $u_d=\exp(d^{-2}\log(1+w))-1$, we have $d^2u_d\to\log(1+w)$. Using $\log(1+y)\sim y$ as $y\downarrow0$, the right-hand side converges to $2\sqrt{L\log(1+w)}$. This proves the first inequality.

For the upper bound, if $v\ge w>0$, the inequality $|M|\le cn$ for every avoiding $n\times n$ matrix gives
\begin{equation}\label{eq:lip}
 Z_n(v)\le (v/w)^{cn}Z_n(w),\qquad
 p_\pi(v)-p_\pi(w)\le c\log(v/w).
\end{equation}
We apply \eqref{eq:lip} with $v=\Phi_b(w)\ge w$ and combine it with \eqref{eq:pc} to obtain
\[
 (b-1)p_\pi(w)\le p_\pi(\Phi_b(w))-p_\pi(w)
 \le c\log(\Phi_b(w)/w),
\]
which proves the second inequality.
\end{proof}

\subsection{Small- and large-weight asymptotics}\label{sec:dilute}
The lower bound \eqref{eq:partiallower} gives the leading term in \eqref{eq:dilute}. To bound the contribution of the other matrices, we view each one as an edge joining its row and column. Isolated edges account for the partial permutations, and the remaining components constrain the number of rows and columns that can be occupied.

\begin{proof}[Proof of Theorem~\ref{thm:endpoints}]
We use the bipartite graph with one vertex for each row and column of an avoiding matrix and an edge for each one. We split its edges into those forming single-edge components and the rest. The single-edge components form a partial permutation matrix, and both parts inherit avoidance of $\pi$. In the remaining graph let $s$ be the number of edges, $u$ and $v$ the numbers of nonisolated row and column vertices, and $t$ the number of degree-one vertices. Each degree-one vertex has a unique incident edge. No edge can be incident to two degree-one vertices, since that edge would form a single-edge component. Hence $t\le s$. The degree sum is at least $t+2(u+v-t)$, so $2s\ge 2(u+v)-t\ge 2(u+v)-s$. Thus
\[
 s\ge\frac23(u+v).
\]
Let $Z_n^{\mathrm{res}}(w)$ be the total weight of avoiding $n\times n$ matrices with no single-edge component in their incidence graph. The all-zero matrix is included. For $0<w<1$, the weight of each such matrix with $u$ nonisolated row vertices and $v$ nonisolated column vertices is at most $w^{2(u+v)/3}$. Choosing the occupied rows and columns and using \eqref{eq:rect} to count the compressed avoiding matrices gives
\[
 Z_n^{\mathrm{res}}(w)\le\sum_{u,v=0}^n\binom nu\binom nv B_\pi^{u+v}w^{2(u+v)/3}
 =(1+B_\pi w^{2/3})^{2n}.
\]
The decomposition into single-edge components and the remaining components gives an injective map into pairs of matrices on the original $n\times n$ grid, since their union recovers the original support. Their supports are disjoint and their numbers of ones add, so the product of their weights is the weight of the original matrix. Dropping the compatibility requirement between the two parts gives
\[
 Q_n(w)\le Z_n(w)\le Q_n(w)Z_n^{\mathrm{res}}(w).
\]
Passing to the limit and applying Lemma~\ref{lem:partial}, we obtain the explicit two-sided estimate for $0<w<1$
\begin{equation}\label{eq:uniform}
 0\le p_\pi(w)-2\log(1+\sqrt{L(\pi)w})\le2\log(1+B_\pi w^{2/3}).
\end{equation}
This proves \eqref{eq:dilute}, and the first limit in \eqref{eq:recover} follows because $w^{2/3}=o(\sqrt w)$.

For the large-weight assertion, we use the fact that every subset of the ones in an extremal avoiding matrix is also avoiding. Its subsets alone give weight $(1+w)^{f(n)}$. Conversely, when $w\ge1$, each avoiding matrix has weight at most $w^{f(n)}$. Thus
\[
 (1+w)^{f(n)}\le Z_n(w)\le Z_n(1)w^{f(n)}.
\]
Passing to the limit gives
\begin{equation}\label{eq:high}
 c_\pi\log(1+w)\le p_\pi(w)\le p_\pi(1)+c_\pi\log w\qquad(w\ge1).
\end{equation}
The lower bound holds for every $w>0$. The large-weight assertion and the second limit in \eqref{eq:recover} follow.
\end{proof}

The function $t\mapsto p_\pi(e^t)$ is convex on $\mathbb R$, since it is the pointwise limit of the convex functions $n^{-1}\log Z_n(e^t)$ (logarithms of sums of exponentials). It is nondecreasing because every matrix weight is nondecreasing in $t$, and it is $c_\pi$-Lipschitz by \eqref{eq:lip}. By convexity and \eqref{eq:high}, its one-sided derivatives tend to $c_\pi$ as $t\to+\infty$. The leading small-weight term is determined by $L(\pi)$, whereas the value at unit weight gives the exponential enumeration of all avoiding binary matrices. In particular equality of two pressure functions implies equality of both classical limits, without any assumption of classical Wilf equivalence.

\subsection{The pressure and near-extremal counts}\label{subsec:near-extremal}
Unlike exact extremal counts, cumulative counts with a positive linear shortfall admit a concatenation argument without requiring attainment of the asymptotic extremal bound. We use the number of ones per row throughout, rather than the fraction of occupied entries.

The transforms in Theorem~\ref{thm:near-extremal} are the Legendre--Fenchel transforms used in large-deviation theory and ensemble equivalence \cite{DemboZeitouni,Touchette}. Our count is cumulative, so \eqref{eq:counts-from-pressure} recovers the rate above each threshold, not the rate at an exact occupancy. Because $c_\pi$ itself is the large-weight slope, two patterns have the same pressure for all $w\ge1$ precisely when they have the same extremal density and the same function $s_\pi$.

\begin{proof}[Proof of Theorem~\ref{thm:near-extremal}]
Fix $\varepsilon>0$. Since $f(n)/n\to c_\pi$, an extremal avoiding matrix contributes to $T_{\pi,n}(\varepsilon)$ for every sufficiently large $n$. The concatenation used in \eqref{eq:super} is injective on ordered pairs of matrices of prescribed sizes and adds their numbers of ones. In particular $T_{\pi,m+n}(\varepsilon)\ge T_{\pi,m}(\varepsilon)T_{\pi,n}(\varepsilon)$. To handle possible zeros at small sizes, we choose $n_0$ such that the counts are positive for every size at least $n_0$. For any $m\ge1$ with $T_{\pi,m}(\varepsilon)>0$, write each sufficiently large $n$ as $qm+r$ with $n_0\le r<n_0+m$, by dividing $n-n_0$ by $m$. Concatenation gives $T_{\pi,n}(\varepsilon)\ge T_{\pi,m}(\varepsilon)^q T_{\pi,r}(\varepsilon)\ge T_{\pi,m}(\varepsilon)^q$. Since $q/n\to1/m$, the lower limit of the rates is at least $m^{-1}\log T_{\pi,m}(\varepsilon)$. Taking the supremum over such $m$ gives the lower bound; the upper limit is at most the same supremum, which is finite since $T_{\pi,n}(\varepsilon)\le Z_n(1)\le B_\pi^n$. This proves the limit formula and, in particular, $T_{\pi,n}(\varepsilon)\le e^{ns_\pi(\varepsilon)}$ for every $n\ge1$, including sizes with zero count.

To prove concavity, let $0<x\le y$ be two shortfalls and $0<a<1$. Put $m_n:=\lfloor an\rfloor$. We concatenate matrices counted at shortfall $y$ in the block of size $m_n$ and at shortfall $x$ in the block of size $n-m_n$. The resulting shortfall per row is at most $x+(m_n/n)(y-x)\le(1-a)x+ay$. Thus $T_{\pi,n}((1-a)x+ay)\ge T_{\pi,n-m_n}(x)T_{\pi,m_n}(y)$. Both block sizes tend to infinity. Taking logarithms, dividing by $n$ and using $m_n/n\to a$ gives
\[
 s_\pi((1-a)x+ay)\ge (1-a)s_\pi(x)+a s_\pi(y).
\]
The cases $a=0$ and $a=1$ give equality, and exchanging $x$ and $y$ handles the other ordering. Monotonicity follows directly from the count.

For $t\ge0$, the weight of the matrices counted by $T_{\pi,n}(\varepsilon)$ is at least $T_{\pi,n}(\varepsilon)e^{t(c_\pi-\varepsilon)n}$. Taking the limit gives the lower bound in \eqref{eq:pressure-from-counts}. For the upper bound, fix $t\ge0$, put $H:=\sup_{\varepsilon>0}\{s_\pi(\varepsilon)-t\varepsilon\}$, which is finite by the bound on $Z_n(1)$, and fix $\eta>0$. For a nonempty class with exactly $j$ ones, we have $j\le f(n)\le c_\pi n$ by \eqref{eq:super}. Its shortfall $d:=c_\pi-j/n$ is therefore nonnegative. It has at most $T_{\pi,n}(d+\eta)$ members, which by the finite-rate bound is at most $e^{n s_\pi(d+\eta)}$. Its contribution to the centered partition sum $e^{-tc_\pi n} Z_n(e^t)$ is therefore at most $e^{n(H+t\eta)}$. There are at most $n^2+1$ such classes. Taking logarithms, dividing by $n$, and sending first $n\to\infty$ and then $\eta\downarrow0$ gives the upper bound.

At any $\varepsilon>0$, concavity gives a supporting line to $s_\pi$ with nonnegative slope $t$. Indeed, the supremum of slopes of secants to the right of $\varepsilon$ is nonnegative by monotonicity and is bounded above by every secant slope to its left. In particular, it is finite, since $s_\pi$ is finite and we may use the secant from $\varepsilon/2$ to $\varepsilon$. We take this supremum for $t$ and obtain $s_\pi(u)-tu\le s_\pi(\varepsilon)-t\varepsilon$ for every $u>0$. Thus this $t$ attains equality in \eqref{eq:counts-from-pressure}, since \eqref{eq:pressure-from-counts} gives the reverse inequality for every $t\ge0$.

For the last assertion, \eqref{eq:pressure-from-counts} makes $h_\pi$ nonincreasing, and \eqref{eq:high} bounds it below by zero. Its limit is its infimum over $t\ge0$. The right limit $s_0:=\lim_{\varepsilon\downarrow0}s_\pi(\varepsilon)$ exists by monotonicity and boundedness. For each fixed $t\ge0$, the inequality $h_\pi(t)\ge s_\pi(\varepsilon)-t\varepsilon$ from \eqref{eq:pressure-from-counts}, followed by $\varepsilon\downarrow0$, gives $h_\pi(t)\ge s_0$. Conversely, \eqref{eq:counts-from-pressure} and $t\varepsilon\ge0$ give $s_\pi(\varepsilon)\ge\inf_{t\ge0}h_\pi(t)$ for every $\varepsilon>0$. Letting $\varepsilon\downarrow0$ proves \eqref{eq:dense-intercept} without assuming that the extremal density is attained at finite size.
\end{proof}

The pattern $12$ illustrates why we cannot simply replace the positive shortfall by zero. In an $n\times n$ matrix, the difference $i-j$ of the row and column indices takes only $2n-1$ values. Two distinct ones with the same difference would form an increasing pair. A matrix avoiding $12$ therefore has at most $2n-1$ ones, so no positive size attains the threshold $2n$. Nevertheless \eqref{eq:p12} below gives $c_{12}=2$ and $p_{12}(w)-2\log w\to\log4$. By \eqref{eq:dense-intercept}, $\lim_{\varepsilon\downarrow0}\exp(s_{12}(\varepsilon))=4$.

For $t\in\mathbb R$ and $w=e^t$, equip $\M_{n,n}(\pi)$ with the probability law assigning mass $w^{|M|}/Z_n(w)$ to $M$, and write $\mathbb E_{n,w}$ for expectation under this law. For a matrix $M$ sampled from this law, put $D_n:=|M|/n$, and set $G(t):=p_\pi(e^t)$. If $G$ is differentiable at $t$, then $D_n\to G'(t)$ in probability under these laws. Indeed,
\[
 \lim_{n\to\infty}\frac1n\log\mathbb E_{n,w} e^{nhD_n}=G(t+h)-G(t).
\]
For each $\varepsilon>0$, differentiability and the exponential Markov inequality with small fixed $h$ of either sign give exponentially small probabilities for $|D_n-G'(t)|\ge\varepsilon$ (cf.~\cite[Section~2.3]{DemboZeitouni}). Since $0\le D_n\le c_\pi$, the expectations converge to the same limit.

\section{Decomposition identities and exact pressure formulas}\label{sec:decomposition}
The identities of B\'ona \cite{BonaRecords} for permutation growth rates and of Cibulka \cite{CibulkaThesis} and Keszegh \cite{Keszegh} for extremal limits suggest studying decomposition at the level of weighted counts. We prove the pressure identity in Theorem~\ref{thm:separator} by combining a coloring argument with an antidiagonal block construction. We then use the identity to obtain exact formulas for monotone patterns and investigate the extent to which the same argument applies to a larger overlap.

\subsection{Decomposition at an internal singleton summand}\label{sec:separator}
The proof of Theorem~\ref{thm:separator} uses two finite-size inequalities rather than an exact factorization. The upper bound adapts the coloring argument of Claesson, Jel\'inek and Steingr\'imsson \cite{CJS}, related to the splittings studied in \cite{JelinekValtr}. The lower bound uses a construction along block antidiagonals (lines of constant index sum) related to the extremal gluing argument of Keszegh \cite{Keszegh} and the staircase proof for permutation growth rates in \cite{APV}.

\begin{figure}[htbp]
\centering
\begin{tikzpicture}[x=.80cm,y=.80cm,every node/.style={font=\small}]
  \foreach \r in {1,...,4}{\foreach \c in {1,...,4}{
    \pgfmathtruncatemacro{\idxsum}{\r+\c}
    \ifnum\idxsum=5
      \fill[black!20] ({\c-1},{\r-1}) rectangle (\c,\r);
      \node at ({\c-.5},{\r-.5}) {$L$};
    \else\ifnum\idxsum=6
      \fill[black!5] ({\c-1},{\r-1}) rectangle (\c,\r);
      \node at ({\c-.5},{\r-.5}) {$R$};
    \else
      \node[black!55] at ({\c-.5},{\r-.5}) {$0$};
    \fi\fi
  }}
  \foreach \i in {1,2,3}{\draw[black!60,thin] (\i,0)--(\i,4) (0,\i)--(4,\i);}
  \draw (0,0) rectangle (4,4);
  \foreach \i in {1,...,4}{\node[font=\scriptsize] at ({\i-.5},-.27) {$\i$};\node[font=\scriptsize] at (-.27,{\i-.5}) {$\i$};}
  \draw[<->,>=stealth,thin] (0,-.65)--(1,-.65) node[midway,below] {$m$};
  \filldraw[fill=black!20,draw=black!60] (4.65,3) rectangle ++(.55,.55);
  \node at (4.925,3.275) {$L$};
  \node[anchor=west,align=left] at (5.35,3.275) {$\pi_L$-avoider\\$i+j=N+1$};
  \filldraw[fill=black!5,draw=black!60] (4.65,1.6) rectangle ++(.55,.55);
  \node at (4.925,1.875) {$R$};
  \node[anchor=west,align=left] at (5.35,1.875) {$\pi_R$-avoider\\$i+j=N+2$};
  \node[anchor=west,align=left,font=\footnotesize] at (4.65,.65) {$4$ blocks of type $L$\\$3$ blocks of type $R$};
\end{tikzpicture}
\caption{The constant-index-sum block construction for $N=4$. Each block is an $m\times m$ matrix. The $N$ blocks with $i+j=N+1$ independently avoid $\pi_L$, the $N-1$ with $i+j=N+2$ independently avoid $\pi_R$, and all other blocks are zero.}
\label{fig:antidiagonal}
\end{figure}
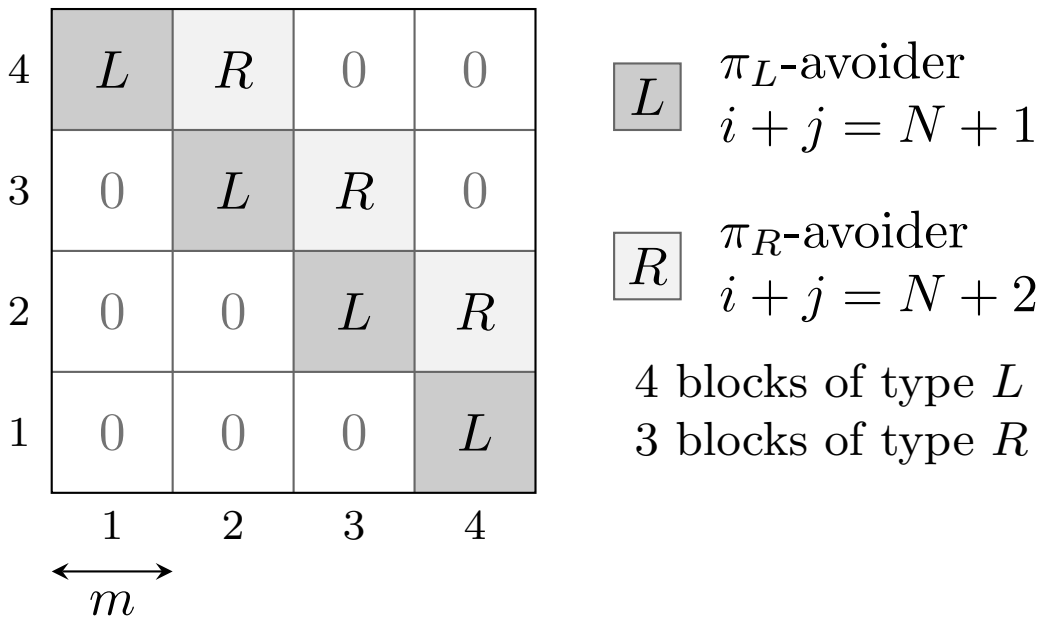

\begin{proof}[Proof of Theorem~\ref{thm:separator}]
We first consider $\pi=\alpha\oplus1\oplus\beta$, with $\pi_L$ and $\pi_R$ as in the statement. In a $\pi$-avoiding $n\times n$ matrix, with $n\ge1$, we color an occupied cell $(i,j)$ red if the submatrix on rows $1,\ldots,i-1$ and columns $1,\ldots,j-1$ avoids $\alpha$, and blue otherwise. The red support avoids $\pi_L$. The final entry of any copy of $\pi_L$ has an occurrence of $\alpha$ strictly southwest of it and would therefore be blue. The blue support avoids $\pi_R$, since the first entry of a copy of $\pi_R$ would have a copy of $\alpha$ strictly southwest of it, forming $\pi$ in the original matrix. The map to the two colored supports is injective, as their union recovers the matrix. Since the supports are disjoint, their weights multiply to the weight of the original matrix. Thus $Z_{n,n}(\pi;w)\le Z_{n,n}(\pi_L;w)Z_{n,n}(\pi_R;w)$.

For the reverse pressure inequality, we fix positive integers $m,N$ and partition a square of side $Nm$ into an $N\times N$ array of blocks of side $m$. We independently fill the blocks with index sum $N+1$ by arbitrary $\pi_L$-avoiders and those with index sum $N+2$ by arbitrary $\pi_R$-avoiders, leaving the other blocks zero (Figure~\ref{fig:antidiagonal}). Suppose a copy of $\pi$ occurs, and consider its internal singleton summand. If the singleton lies on the first antidiagonal, the block indices of every entry of the preceding $\alpha$ are coordinatewise at most those of the singleton. No occupied block lies on an earlier antidiagonal, so the sums of the block indices must be equal. Both coordinates therefore agree, placing a copy of $\pi_L$ in the singleton's block. If the singleton lies on the second antidiagonal, the block indices of every entry of the succeeding $\beta$ are coordinatewise at least those of the singleton. No occupied block lies on a later antidiagonal, so the same comparison places a copy of $\pi_R$ in that block. Thus the construction avoids $\pi$. It follows that
\[
 Z_{Nm,Nm}(\pi;w)\ge Z_{m,m}(\pi_L;w)^N Z_{m,m}(\pi_R;w)^{N-1}.
\]
Taking logarithms, dividing by $Nm$ and letting $N\to\infty$, we obtain
\[
 p_\pi(w)\ge m^{-1}\log Z_{m,m}(\pi_L;w)+m^{-1}\log Z_{m,m}(\pi_R;w).
\] Letting $m\to\infty$ gives the reverse inequality in \eqref{eq:separator}. Reflecting the columns sends a direct sum to the skew sum of the corresponding complemented permutations and preserves the number of ones. Applying the direct-sum identity to the complements of $\alpha$ and $\beta$ therefore proves the skew-sum statement. Applying the two endpoint limits in \eqref{eq:recover} (taking positive square roots for the first) to \eqref{eq:separator} gives the asserted identities for $\sqrt{L(\pi)}$ and $c_\pi$.
\end{proof}

\subsection{Exact weighted enumeration for monotone patterns}\label{sec:mono}
For a monotone forbidden pattern, the additive identity reduces the computation of the pressure to the case of length two. We first determine the finite weighted count in that case.

\begin{theorem}\label{thm:mono}
For every $k\ge2$ and $w>0$,
\begin{equation}\label{eq:mono}
 p_{\iota_k}(w)=2(k-1)\log\bigl(1+w+\sqrt{w(1+w)}\bigr).
\end{equation}
The same formula holds for $p_{\delta_k}(w)$.
\end{theorem}
\begin{proof}[Proof of Theorem~\ref{thm:mono}]
Two cells $(i,j)$ and $(i',j')$ are comparable in the coordinatewise order if one has both indices at most those of the other. The occupied cells form a chain in this order if and only if the matrix avoids $21$. Fix $w>0$ and put $C_{m,n}:=Z_{m,n}(21;w)$ for $m,n\ge0$. The northeast corner is comparable with every other cell, so it can be filled independently. Excluding this corner, any occupied cell in the last row is incomparable with any occupied cell in the last column (Figure~\ref{fig:corner}). Thus at least one of these two boundary strips must be empty. The two cases overlap in the fillings supported on the interior. Inclusion--exclusion gives, for $m,n\ge0$,
\begin{equation}\label{eq:chainrec}
 C_{m+1,n+1}=(1+w)\bigl(C_{m,n+1}+C_{m+1,n}-C_{m,n}\bigr),
 \qquad C_{0,n}=C_{m,0}=1.
\end{equation}

\begin{figure}[htbp]
\centering
\begin{tikzpicture}[x=.61cm,y=.61cm,every node/.style={font=\small}]
  \fill[black!12] (0,3) rectangle (4,4);
  \fill[black!12] (4,0) rectangle (5,3);
  \fill[black!25] (4,3) rectangle (5,4);
  \foreach \i in {1,2,3,4}{\draw[black!50,thin] (\i,0)--(\i,4);}
  \foreach \i in {1,2,3}{\draw[black!50,thin] (0,\i)--(5,\i);}
  \draw (0,0) rectangle (5,4);
  \draw[line width=.8pt] (0,3)--(5,3) (4,0)--(4,4);
  \node[fill=white,inner sep=2pt] at (2,1.5) {interior};
  \fill (1.5,3.5) circle[radius=3pt];
  \fill (4.5,1.5) circle[radius=3pt];
  \draw[fill=white,line width=.8pt] (4.5,3.5) circle[radius=3pt];
  \node[anchor=west] at (5.2,1.5) {last column};
  \node[anchor=south] at (2,4.18) {last row};
  \draw[thin] (4.67,3.5)--(5.15,3.5);
  \node[anchor=west] at (5.2,3.5) {optional corner};
\end{tikzpicture}
\caption{The two solid dots mark incomparable boundary positions, which cannot both be occupied in a $21$-avoiding filling. The shaded northeast corner (open circle) is optional and comparable with every position.}
\label{fig:corner}
\end{figure}
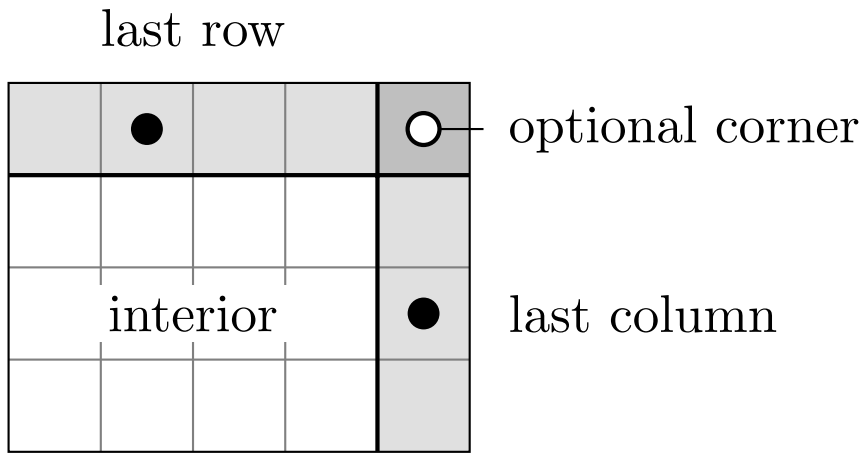

The boundary values in \eqref{eq:chainrec} follow from the unique empty matrix of each size with a zero dimension. To solve the recurrence for positive side lengths, we put $t:=w/(1+w)$ and
$V_{a,b}(t):=\sum_{j\ge0}\binom{a}{j}\binom{b}{j}t^j$ for $a,b\ge0$, using zero for out-of-range binomial coefficients. Pascal's identity gives
\[
 V_{a+1,b+1}(t)-V_{a+1,b}(t)-V_{a,b+1}(t)+V_{a,b}(t)=tV_{a,b}(t).
\]
Because $1-t=1/(1+w)$, the quantities $(1+w)^{a+b+1}V_{a,b}(t)$ obey \eqref{eq:chainrec} for $C_{a+1,b+1}$. They have the correct one-row and one-column values, since every subset of a single row or column is allowed. Induction on the sum of the two side lengths gives $C_{a+1,b+1}=(1+w)^{a+b+1}V_{a,b}(t)$ for all $a,b\ge0$. In particular,
\begin{equation}\label{eq:chaincoef}
 Z_{n,n}(21;w)=(1+w)^{2n-1}
 \sum_{j=0}^{n-1}\binom{n-1}{j}^2\left(\frac{w}{1+w}\right)^j.
\end{equation}
The bounds in \eqref{eq:binomial} now imply
\begin{equation}\label{eq:p12}
 p_{12}(w)=p_{21}(w)=2\log\bigl(1+w+\sqrt{w(1+w)}\bigr),
\end{equation}
where column reflection exchanges $12$ and $21$.

For $k\ge3$, we apply Theorem~\ref{thm:separator} to
$\iota_k=1\oplus1\oplus\iota_{k-2}$. It gives
$p_{\iota_k}(w)=p_{12}(w)+p_{\iota_{k-1}}(w)$.
Induction starting from \eqref{eq:p12} proves \eqref{eq:mono}, and column reflection gives the decreasing case.
\end{proof}

Taylor expansion of \eqref{eq:mono} gives
\begin{align*}
 p_{\iota_k}(w)&=2(k-1)\sqrt w+(k-1)w+O_k(w^{3/2})\quad(w\downarrow0),\\
 p_{\iota_k}(w)&=2(k-1)\log w+2(k-1)\log2+O_k(w^{-1})\quad(w\to\infty).
\end{align*}
Comparing these expansions with the dilute and dense limits in Theorem~\ref{thm:endpoints}, we recover the classical values $L(\iota_k)=(k-1)^2$ and $c_{\iota_k}=2(k-1)$. For $n\ge k$, let $H_{n,k}(z)$ be the Hilbert series of the polynomial ring in $n^2$ variables over a field modulo the ideal generated by the $k\times k$ minors of the generic $n\times n$ matrix. The diagonal Gr\"obner basis of the determinantal ideal \cite{HerzogTrung} identifies standard monomials with supports avoiding $\iota_k$. Each variable in the support contributes $\sum_{j\ge1}z^j=z/(1-z)$ to the generating function by degree. Hence
\[
 H_{n,k}(z)=Z_{n,n}\bigl(\iota_k;z/(1-z)\bigr),\qquad 0<z<1.
\]
The Hilbert-series formulas of Conca and Herzog \cite{ConcaHerzog} thus determine the finite weighted enumerator by substituting $z=w/(1+w)$. We obtain the limiting exponential rate directly from the pressure decomposition identity.

Brualdi and Cao \cite{BrualdiCao} study the extremal structure of monotone-pattern-avoiding matrices, and Eu and Lee \cite{EuLee} enumerate maximal such matrices via nonintersecting lattice paths and plane partitions. Their enumeration concerns maximal fillings, whereas the partition function sums over all avoiding matrices, with weight determined by the number of ones. In particular, the large-weight constant in \eqref{eq:dense-intercept} concerns a near-extremal count and is not obtained by assuming that the exact threshold $c_\pi n$ is attained. At unit weight our formula gives the binary matrix growth constant
\[
 \lim_{n\to\infty}|\M_{n,n}(\iota_k)|^{1/n}=(6+4\sqrt2)^{k-1}.
\]

\subsection{Patterns of length three}
The known finite equinumeration for patterns of length three gives another explicit pressure formula.

\begin{corollary}\label{cor:length3}
For every $\pi\in S_3$ and $w>0$,
\[
 p_\pi(w)=4\log\bigl(1+w+\sqrt{w(1+w)}\bigr).
\]
In fact $Z_{m,n}(\pi;w)$ is independent of $\pi\in S_3$ for every rectangle.
\end{corollary}
\begin{proof}[Proof of Corollary~\ref{cor:length3}]
The bijection of de Mier \cite{deMier} (see \cite[Theorem~1.4]{CibulkaThesis}) between fillings avoiding $P_{123}$ and those avoiding $P_{213}$ preserves the number of ones in every row and column. In particular, the binary weighted enumerators for $123$ and $213$ agree in every rectangle. Row and column reflections give the equality for all six patterns. The pressure formula now follows from Theorem~\ref{thm:mono}.
\end{proof}

For monotone patterns of length $k\ge2$, differentiating \eqref{eq:mono} with respect to $\log w$ gives the limiting number of ones per row under the weighted law,
\[
 (k-1)\left(\frac{w}{1+w}+\sqrt{\frac{w}{1+w}}\right).
\]
The same expression with $k=3$ applies to every pattern of length three. At $w=1$, this gives $(k-1)(1+\sqrt2)/2$ under the uniform law.

\subsection{Consequences for the two limits}
The limit identities in Theorem~\ref{thm:separator} yield a reduction for the optimal quadratic coefficient.

\begin{corollary}\label{cor:separatorlimits}
Under the hypotheses of Theorem~\ref{thm:separator}, writing $\eta_\gamma:=\sqrt{L(\gamma)}/c_\gamma$ for any pattern $\gamma$ of length at least two, we have
\begin{equation}\label{eq:average}
 \eta_\pi=\frac{c_{\pi_L}\eta_{\pi_L}+c_{\pi_R}\eta_{\pi_R}}{c_{\pi_L}+c_{\pi_R}}.
\end{equation}
\end{corollary}
\begin{proof}[Proof of Corollary~\ref{cor:separatorlimits}]
Divide the identity for $\sqrt{L(\pi)}$ in Theorem~\ref{thm:separator} by the corresponding identity for $c_\pi$ to obtain \eqref{eq:average}.
\end{proof}

It follows that the supremum of $L(\pi)/c_\pi^2$ is unchanged when we restrict to patterns with no internal singleton summand in either orientation. Each decomposition produces two strictly shorter patterns, and the weighted average in \eqref{eq:average} bounds the original ratio by the larger of their ratios. Iteration therefore terminates in the desired class. This is not a reduction to simple permutations, which are permutations with no interval of consecutive positions and consecutive values other than singletons and the entire permutation \cite{AlbertAtkinson,Vatter}. For example, $2143$ is not simple and has no internal singleton summand in either orientation.

\subsection{An overlap along a decreasing pair}
For an overlap along a decreasing pair, the coloring of Cibulka \cite[Claim~1.18]{CibulkaThesis} gives a one-sided weighted inequality. The example below shows that it can be strict, unlike the singleton identity.

\begin{proposition}\label{prop:two-entry-glue}
Let $\alpha$ and $\beta$ be nonempty permutations, and put $\pi:=\alpha\oplus21\oplus\beta$, $\pi_L:=\alpha\oplus21$ and $\pi_R:=21\oplus\beta$. For $n\ge1$ and $w>0$,
\begin{equation}\label{eq:two-entry-glue}
 Z_{n,n}(\pi;w)\le Z_{n,n}(\pi_L;w)Z_{n,n}(\pi_R;w).
\end{equation}
Consequently,
\[
 p_\pi(w)\le p_{\pi_L}(w)+p_{\pi_R}(w),\qquad
 \sqrt{L(\pi)}\le\sqrt{L(\pi_L)}+\sqrt{L(\pi_R)},\qquad
 c_\pi\le c_{\pi_L}+c_{\pi_R}.
\]
\end{proposition}
\begin{proof}[Proof of Proposition~\ref{prop:two-entry-glue}]
Scan occupied cells from left to right by column and from bottom to top within each column. Color a cell red if coloring it blue would complete a blue copy of $\pi_L$, or if a red cell lies strictly southwest of it; otherwise color it blue. The blue support avoids $\pi_L$. Each red cell $u$ has a red predecessor $z$ (possibly $u$ itself) with both indices at most those of $u$, at which coloring blue would have completed a blue copy of $\pi_L$. Indeed, if a red cell was colored solely because of a red cell strictly southwest of it, we move to such a predecessor. Both indices decrease strictly, so this procedure terminates at a cell colored red by the completion rule. The cell $z$ is the rightmost entry of the resulting copy of $\pi_L$, and all other entries of that copy are blue.

Suppose the red support contains $\pi_R$, with bottom-right and top-left cells $u,v$ of its $21$ block. Take the copy of $\pi_L$ associated with $u$. Its $\alpha$ entries are strictly below $u$. If they all lie strictly to the left of $v$, they combine with the red copy to give $\pi$. Otherwise some entry of the earlier $\alpha$ lies in the column of $v$ or to its right. Both entries of the earlier $21$ then lie strictly to the right of $v$. Its top-left cell is blue, so it cannot lie strictly above the red cell $v$, by the coloring rule. The top-left cell is the highest entry of the earlier copy of $\pi_L$; its rightmost entry is $z$. Thus this entire copy lies in rows at most the row of $v$ and columns at most the column of $u$. All entries of the red $\beta$ lie strictly above $v$ and strictly to the right of $u$, so they combine with the earlier copy to give $\pi$. Both cases contradict avoidance.

The disjoint colored supports recover the original matrix and their weights multiply, giving \eqref{eq:two-entry-glue}. The pressure inequality follows by taking normalized logarithms and limits; the remaining inequalities follow from \eqref{eq:recover}.
\end{proof}

For $1324=1\oplus21\oplus1$, the two pieces are $132$ and $213$. Both have Stanley--Wilf limit four, whereas B\'ona \cite{Bona1324} proved $L(1324)<16$; Bevan, Brignall, Elvey Price and Pantone \cite{BBEP} subsequently established $L(1324)\le13.5$. Brignall \cite{Brignall1324} has since obtained the upper bound $13.167248$ in a preprint. Thus the pressure inequality is strict for all sufficiently small positive weights, by \eqref{eq:dilute}. In contrast, its two sides have the same leading term at large weights. The layered formula \cite[Theorem~1.6]{CibulkaThesis} gives $c_{1324}=8$, while each piece has extremal density four.

\section{Bounds from the structure of forbidden patterns}\label{sec:structure}
We derive structure-dependent bounds using order restrictions within grid rows or columns and permutation inflations.

\subsection{Occupancy estimates from forced orders}\label{sec:orders}
In the proof of Theorem~\ref{thm:main}, we estimate the mean count separately for each occupied cell. An occurrence of a matrix obtained by merging consecutive rows or columns of the forbidden permutation matrix can force an ordering of points across cells in a common grid row or column. Fix a pattern $\pi$ of length at least two, an integer $n\ge1$ and $x>0$. We use the point process and grid of Section~\ref{sec:poisson} with $R=n\sqrt{x}$. We retain $\mathbb P$ and $\mathbb E$ for the unconditioned Poisson law and expectation, and $\mathbb P_R$ and $\mathbb E_R$ for probability and expectation conditional on $A_R$.

Fix an integer $r\ge1$ and choose $r$ distinct grid cells in a common row or a common column, with a specified order of the cells. Such a choice requires $r\le n$. We require every point in each cell to precede every point in the next along the first coordinate for cells in a common row and along the second coordinate for cells in a common column. The following functions describe the mean occupancy when all these cells are nonempty and satisfy this order (as shown in Appendix~\ref{sec:coupling}). Put
\begin{equation}\label{eq:mr}
 \mathcal Q_r(x):=\sum_{j\ge r}\binom{j-1}{r-1}\frac{x^j}{j!},\qquad
 m_r(x):=\frac{x\mathcal Q_r'(x)}{r\mathcal Q_r(x)}.
\end{equation}
For $r=1,2$, summing the series gives $\mathcal Q_1(x)=e^x-1$ and $\mathcal Q_2(x)=(x-1)e^x+1$. Hence $m_1(x)=x/(1-e^{-x})$ and $m_2(x)=x^2/[2(x-1+e^{-x})]$.

The following lemma bounds the conditional mean occupancy under an additional avoidance constraint.

\begin{lemma}\label{lem:ordered}
For the fixed $r$ cells, condition under $\mathbb P$ on each cell being nonempty and on the specified order along their common coordinate interval. This conditioning event has positive probability, since it holds when there is one point in each cell with the prescribed coordinate order. Further conditioning on an event that is decreasing under inclusion and has positive conditional probability can only decrease the mean total number of points in these $r$ cells, which is therefore at most $r m_r(x)$. For every integer $r\ge1$ and $x>0$,
\[
 1+\frac{x}{r+1}<m_r(x)<1+\frac{x}{r},\qquad m_{r+1}(x)<m_r(x).
\]
\end{lemma}
The proof, which uses a coupling of uniform positive compositions and order statistics, is given in Appendix~\ref{sec:coupling}.

Since $m_r(x)$ decreases with $r$, we seek long chains of forced comparisons in the occupied-cell matrix.

Fix an arbitrary $n\times n$ binary matrix $M$. We merge any two consecutive rows of $P_\pi$ by replacing them with their coordinatewise maximum, or perform the analogous operation on consecutive columns. An occurrence of such a merged matrix in $M$ specifies two distinct occupied cells in a common row or column. If $M$ is the occupied-cell matrix of a point configuration and we could choose one point from each of these two cells in the order prescribed by the original permutation along the common coordinate, then, together with a point chosen from each of the other witnessing cells, they would realize $\pi$. Hence avoidance forces all points in these two cells to occur in the opposite order along the common coordinate. The implication uses only the occupied-cell matrix, not the positions of the other witness points within their cells.

\begin{figure}[htbp]
\centering
\begin{tikzpicture}[x=.62cm,y=.62cm,>=stealth,every node/.style={font=\small},line cap=round]
  \node[font=\small\bfseries] at (1.5,3.75) {$P_{123}$};
  \node[font=\small\bfseries] at (6.2,3.75) {Merged rows};
  \node[font=\small\bfseries] at (11.1,3.75) {Forced order};
  \foreach \c/\r in {0/0,1/1}{\fill[black!15] (\c,\r) rectangle ++(1,1);}
  \foreach \i in {1,2}{\draw[black!60,thin] (\i,0)--(\i,3) (0,\i)--(3,\i);}
  \draw (0,0) rectangle (3,3);
  \foreach \c/\r in {0/0,1/1,2/2}{\node at ({\c+.5},{\r+.5}) {$1$};}
  \draw[->,thin] (3.25,1.5)--(4.45,1.5);
  \begin{scope}[shift={(4.7,.5)}]
    \fill[black!15] (0,0) rectangle (2,1);
    \draw[black!60,thin] (1,0)--(1,2) (2,0)--(2,2) (0,1)--(3,1);
    \draw (0,0) rectangle (3,2);
    \foreach \c/\r in {0/0,1/0,2/1}{\node at ({\c+.5},{\r+.5}) {$1$};}
    \node[font=\scriptsize] at (.5,-.28) {$u$};
    \node[font=\scriptsize] at (1.5,-.28) {$v$};
  \end{scope}
  \draw[->,thin] (7.95,1.5)--(9.0,1.5);
  \begin{scope}[shift={(9.3,0)}]
    \fill[black!15] (0,0) rectangle (2.4,1.65);
    \draw[black!60,thin] (0,0) rectangle (3.6,2.85);
    \draw[black!60,thin] (1.2,0)--(1.2,2.85) (2.4,0)--(2.4,2.85) (0,1.65)--(3.6,1.65);
    \node[font=\scriptsize] at (.6,-.25) {$u$};
    \node[font=\scriptsize] at (1.8,-.25) {$v$};
    \draw[densely dashed,black!70] (0,.84)--(2.4,.84);
    \foreach \a/\b in {.30/1.05,.90/1.37,1.52/.30,2.03/.58,3.02/2.27}{\fill (\a,\b) circle[radius=2pt];}
    \draw[->,thin] (3.85,0)--(3.85,1.65) node[midway,right,font=\scriptsize,align=left] {first\\coordinate};
  \end{scope}
  \node[font=\footnotesize] at (6.2,-.85) {merge rows 1 and 2};
  \node[font=\footnotesize] at (11.1,-.85) {$v\longrightarrow u$};
\end{tikzpicture}
\caption{Merging the first two rows of $P_{123}$ gives a witness with occupied cells $u$ and $v$ in a common row. To avoid $123$, every point in $v$ must have a smaller first coordinate than every point in $u$ (the first coordinate increases upward). Otherwise a point in $u$ followed by a point in $v$, together with a point in the northeast witness cell, realizes $123$. The directed comparison is from $v$ to $u$. Blank entries of the merged matrix impose no restrictions.}
\label{fig:forced-order}
\end{figure}
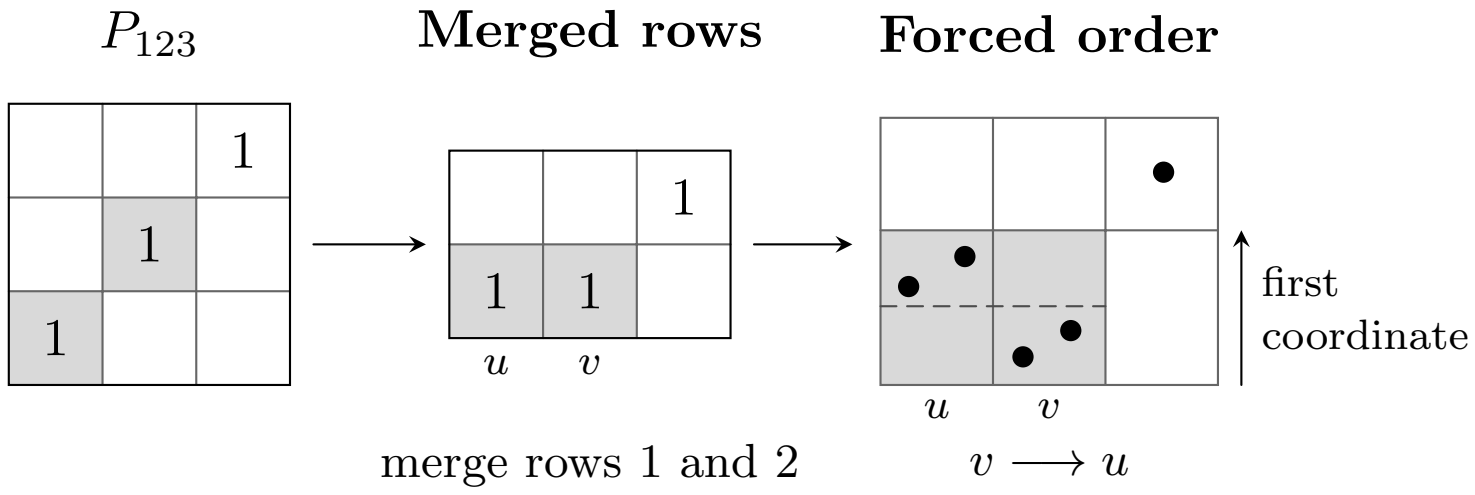

Figure~\ref{fig:forced-order} gives an example for $\pi=123$.

For each row and each column of $M$, we construct a separate directed graph on its occupied cells. For each merged-pattern occurrence, let $u$ and $v$ be the two occupied cells corresponding to the merged entries, labeled so that the entry corresponding to $v$ has the smaller index in the merged coordinate of $P_\pi$. We put an edge from $u$ to $v$. In an avoiding point configuration with occupied-cell matrix $M$, this edge forces all points of $u$ to precede all points of $v$ along that coordinate. The graphs depend on the forbidden pattern $\pi$ as well as on $M$. A directed path through $r$ distinct cells in one of these graphs implies the total order along the corresponding common coordinate required in Lemma~\ref{lem:ordered}. We call the vertex set $H$ of such a path a chain and write $|H|=r$ for its cardinality. In an abstract binary matrix, a row or column graph may contain opposite edges or directed cycles. Neither is possible within one such graph when $M$ is realized by an avoiding point configuration, since the cells are nonempty and the comparisons then give strict inequalities in a single coordinate. For arbitrary matrices we use the same definition of chains by directed paths with distinct vertices in a single row or column graph.

Several chains can share cells. We use a fractional matching to count the reduction in mean occupancy at most once at each cell.

\begin{theorem}\label{thm:fractional}
Let $\pi$, $n$, $x$ and $R=n\sqrt{x}$ be as above, and let $M$ be an $n\times n$ binary matrix with $\mathbb P_R(\mathsf M_{R,n}=M)>0$. Let $\mathcal H(M)$ be the family of chains in $M$ of size at least two. For every fractional matching of this family, that is, nonnegative weights $(\lambda_H)_{H\in\mathcal H(M)}$ satisfying $\sum_{H\in\mathcal H(M):\,v\in H}\lambda_H\le1$ at each occupied cell $v$, we have
\begin{equation}\label{eq:fractional}
 \mathbb E_R[N_R\mid\mathsf M_{R,n}=M]\le m_1(x)|M|-
 \sum_{H\in\mathcal H(M)}\lambda_H|H|\bigl(m_1(x)-m_{|H|}(x)\bigr).
\end{equation}
\end{theorem}
\begin{proof}[Proof of Theorem~\ref{thm:fractional}]
For a cell $v$, write $M_v$ for the corresponding entry of $M$. Put $A_M:=A_R\cap\{\mathsf M_{R,n}=M\}$. All conditional expectations on this event under $\mathbb P$ coincide with the corresponding expectations under $\mathbb P_R$ given $\mathsf M_{R,n}=M$. For a chain $H\in\mathcal H(M)$, let $Y$ be the configuration outside its cells and set $N_H:=\sum_{v\in H}N_v$. Under $\mathbb P$, the process in $H$ is independent of $Y$. If the exterior agrees with $M$, the event $A_M$ requires positive occupancy of the cells in $H$ and avoidance with that exterior. The witness argument also forces the prescribed order of the cells, so imposing this order does not change the event up to a null set. With the exterior fixed, the remaining avoidance restriction is decreasing under inclusion.

Lemma~\ref{lem:ordered} therefore gives, for almost every $Y$,
\[
 \mathbb E[N_H\mathbf 1_{A_M}\mid Y]
 \le |H|m_{|H|}(x)\,\mathbb P(A_M\mid Y).
\]
When the exterior does not agree with $M$, or when the conditional event has probability zero for any other reason, both sides vanish. Averaging and dividing by $\mathbb P(A_M)>0$, we obtain $\sum_{v\in H}e_v\le |H|m_{|H|}(x)$, where $e_v:=\mathbb E_R[N_v\mid\mathsf M_{R,n}=M]$. For a single occupied cell the same argument, with no order restriction, gives $e_v\le m_1(x)$. All these estimates use the same conditioning event $A_M$. For each occupied cell $v$ put $d_v:=m_1(x)-e_v\ge0$. Since the other cells are empty on $A_M$, we have $\mathbb E_R[N_R\mid\mathsf M_{R,n}=M]=\sum_{v:M_v=1}e_v$. Summing over occupied cells gives
\[
 \sum_{v:M_v=1}d_v\ge\sum_{H\in\mathcal H(M)}\lambda_H\sum_{v\in H}d_v
 \ge\sum_{H\in\mathcal H(M)}\lambda_H|H|\bigl(m_1(x)-m_{|H|}(x)\bigr),
\]
which is equivalent to \eqref{eq:fractional}.
\end{proof}

We next bound the number of cells left after deleting disjoint chains.

For integers $r\ge2$ and $n\ge1$, let $f_{\pi,r}(n)$ denote the maximum number of ones in a $\pi$-avoiding $n\times n$ matrix with no chain of $r$ cells in any of its row or column graphs, and put $c_{\pi,r}:=\limsup_{n\to\infty}f_{\pi,r}(n)/n$. The maximum exists since the all-zero matrix is admissible. A chain of $r+1$ cells contains a chain of $r$ cells, so the constants are nondecreasing in $r$. They lie in $[0,c_\pi]$. In particular $c_{\pi,2}$ is the extremal density obtained by forbidding all the merged matrices in addition to $\pi$.

Deleting chains in decreasing order of size gives the following bound in terms of these extremal densities.

\begin{theorem}\label{thm:multi}
For every permutation $\pi$ of length at least two and every integer $q\ge2$,
\begin{equation}\label{eq:multi}
 \sqrt{L(\pi)}\le\inf_{x>0}\frac{1}{\sqrt{x}}\left[m_q(x)c_\pi+
 \sum_{r=2}^q\bigl(m_{r-1}(x)-m_r(x)\bigr)c_{\pi,r}\right].
\end{equation}
\end{theorem}
\begin{proof}[Proof of Theorem~\ref{thm:multi}]
Fix $x>0$ and an integer $n\ge1$, with $R=n\sqrt{x}$. Fix a realization $M$ of $\mathsf M_{R,n}$ with positive $\mathbb P_R$-probability. Starting at size $q$ and proceeding down to size two, we select and delete chains of the current size until none remains, using any fixed deterministic rule to resolve choices. Let $U_r$ be the number of occupied cells remaining after stage $r$ and set $U_{q+1}:=|M|$. The remaining matrix still avoids $\pi$ and, by exhaustion of the stage, has no chain of $r$ cells. Hence $U_r\le f_{\pi,r}(n)$. Every chain selected in a remaining matrix is also ordered in $M$, since each merged occurrence witnessing its order remains present when the deleted cells are restored.

The selected chains are disjoint, so we can apply Theorem~\ref{thm:fractional} with unit weight on each of them. The chains removed at stage $r$ contain $U_{r+1}-U_r$ cells in total and have mean count at most $m_r(x)(U_{r+1}-U_r)$ when summed over those chains. The $U_2$ remaining cells contribute at most $m_1(x)U_2$. Collecting terms in the resulting bound $m_1(x)U_2+\sum_{r=2}^q m_r(x)(U_{r+1}-U_r)$ gives
\[
 \mathbb E_R[N_R\mid\mathsf M_{R,n}=M]\le m_q(x)|M|+
 \sum_{r=2}^q\bigl(m_{r-1}(x)-m_r(x)\bigr)U_r.
\]
The right-hand side is bounded above by $m_q(x)c_\pi n+\sum_{r=2}^q(m_{r-1}(x)-m_r(x))f_{\pi,r}(n)$, uniformly over all realizations of positive probability. By the law of total expectation this also bounds $\mathbb E_R N_R$. We divide by $R=n\sqrt{x}$. The coefficients are nonnegative by Lemma~\ref{lem:ordered}, so taking the limit superior bounds the normalized extremal terms by $c_{\pi,r}$ with the corresponding coefficients. Lemma~\ref{lem:poismean} identifies the limit on the left. The result holds at every $x>0$, so we take the infimum.
\end{proof}

If we select and delete only chains of a fixed size $r\ge2$ until none remains, the same argument gives the simpler estimate
\begin{equation}\label{eq:single-r}
 \frac{L(\pi)}{c_\pi^2}\le\inf_{x>0}\frac{[m_r(x)+(m_1(x)-m_r(x))c_{\pi,r}/c_\pi]^2}{x}.
\end{equation}
This strictly improves Theorem~\ref{thm:main} whenever $c_{\pi,r}<c_\pi$: evaluate the right-hand side at the positive minimizer $x_0$ from the proof of that theorem and use $m_r(x_0)<m_1(x_0)$. The improvement need not be uniform in the forbidden pattern. For increasing patterns, an exact calculation at $r=2$ shows how close the auxiliary density can be to $c_\pi$.

\begin{proposition}\label{prop:monomerged}
For the increasing pattern of length $k\ge2$, we have $c_{\iota_k,2}=2k-3$.
\end{proposition}
\begin{proof}[Proof of Proposition~\ref{prop:monomerged}]
For all sufficiently large $n$, a band of $2k-3$ consecutive index antidiagonals centered in an $n\times n$ square has $(2k-3)n-O_k(1)$ cells. We fill these cells with ones. A copy of a merged increasing pattern of length $k$ uses $k$ cells in nondecreasing coordinate order, with $k-2$ strictly increasing steps in both coordinates and one step strictly increasing in one coordinate. The coordinate sum increases by at least $2k-3$ along the copy, whereas it ranges over only $2k-4$ within the band. A strict copy of $\iota_k$ requires still greater increase. This proves the lower bound.

For the upper bound, we index rows and columns from $1$ to $n$ and partition the cells $(i,j)$ by the value of $\lfloor(j-i+n-1)/2\rfloor$. This gives at most $n$ classes, each consisting of one or two consecutive diagonals of constant $j-i$. Within a class, order the cells by increasing $i+j$. Distinct cells cannot tie, since $i+j$ and $j-i$ have the same parity and the two admissible differences are consecutive. Since the coordinate sum increases while the coordinate difference changes by at most one, neither coordinate decreases. If the sum increases by at least two, both coordinates increase strictly.

If a class contained at least $2k-2$ occupied cells, we could number its first $2k-2$ cells in this order and select the first cell and the $k-1$ cells with even indices. All consecutive pairs after the first increase strictly in both coordinates because an intervening occupied cell separates them in the order. The first pair either increases strictly in both coordinates or shares exactly one coordinate. We obtain a copy of $\iota_k$ in the first case and a copy of a pattern obtained by merging its first two rows or columns in the second. Thus each class has at most $2k-3$ occupied cells, giving the bound $(2k-3)n$.
\end{proof}

Since $c_{\iota_k}=2(k-1)$, the ratios $c_{\iota_k,r}/c_{\iota_k}$ tend to one as $k\to\infty$, uniformly over $r\ge2$. Yet $L(\iota_k)/c_{\iota_k}^2=1/4$. Thus these auxiliary extremal ratios alone do not account for the small quadratic ratio of monotone patterns; the exact decomposition of Theorem~\ref{thm:separator} supplies a different mechanism in that case.

\subsection{Upper bounds for permutation inflations}\label{sec:inflation}
We use inflation in the sense of Albert and Atkinson \cite{AlbertAtkinson} (see also \cite{Vatter}). For $\sigma\in S_s$ and nonempty permutations $\beta_1,\ldots,\beta_s$, the inflation $\sigma[\beta_1,\ldots,\beta_s]$ replaces the $i$th entry of the skeleton $\sigma$ by an interval order-isomorphic to $\beta_i$, with the intervals arranged in the relative order of $\sigma$. The inflation is uniform if all $\beta_i$ are equal. Unlike the additive identity, inflation need not provide an exact decomposition of either classical limit. Instead, we use the extremal bound for the skeleton to constrain how many occupied cells can contain a copy of the block pattern.

For a pattern $\gamma$ of length at least two and $x>0$, put
\[
 \mathcal F_\gamma(x):=\sum_{j\ge0}\frac{|\Av_j(\gamma)|x^j}{(j!)^2},
 \qquad \mathcal{A}_\gamma(x):=\mathcal F_\gamma(x)-1,\quad \mathcal{B}_\gamma(x):=e^x-\mathcal F_\gamma(x),
\]
with $|\Av_0(\gamma)|=1$. The series converges for every $x>0$ because $|\Av_j(\gamma)|\le j!$. After multiplication by the Poisson normalization $e^{-x}$, $\mathcal A_\gamma(x)$ and $\mathcal B_\gamma(x)$ are respectively the probabilities of a nonempty cell avoiding $\gamma$ and a cell containing $\gamma$.

The parameter $t$ in the following bound is an additional weight for cells containing the block pattern.

\begin{theorem}\label{thm:inflation}
Suppose that $\pi,\sigma,\beta$ have length at least two and $\pi$ is contained in $\sigma[\beta,\ldots,\beta]$. Then for every $x>0$ and $0<t\le1$,
\begin{equation}\label{eq:inflation}
 2\sqrt{L(\pi)x}\le p_\pi(\mathcal{A}_\beta(x)+t \mathcal{B}_\beta(x))-c_\sigma\log t.
\end{equation}
\end{theorem}
\begin{proof}[Proof of Theorem~\ref{thm:inflation}]
For each positive integer $n$, we partition a square of side $R:=n\sqrt{x}$ into $n^2$ cells of area $x$ and use the notation $A_R$ and $\mathsf M_{R,n}$ of Section~\ref{sec:poisson}. Let $J$ be the number of grid cells whose induced permutation contains $\beta$. On $A_R$, the matrix $\mathsf M_{R,n}$ avoids $\pi$. Also, the marked cells containing $\beta$ avoid $\sigma$ as a binary matrix. Indeed, a copy of $\sigma$ in marked cells would supply one copy of $\beta$ in each selected cell. Their distinct grid rows and columns place these copies in the order of $\sigma$, so their union contains the inflation and hence $\pi$. It follows that $J\le c_\sigma n$ on $A_R$.

Since $0<t\le1$, we have $t^{c_\sigma n}\mathbb P(A_R)\le\mathbb E[t^J\mathbf1_{A_R}]$. For the upper bound, we retain only the restriction that $\mathsf M_{R,n}$ avoids $\pi$. For any fixed avoiding support, independence under the original law lets us multiply the cell weights. An empty cell has mass $e^{-x}$ and an occupied cell has weighted mass $e^{-x}w$, where $w:=\mathcal{A}_\beta(x)+t\mathcal{B}_\beta(x)$. Hence
\[
 t^{c_\sigma n}e^{-n^2x}\mathcal F_\pi(n^2x)
 \le \mathbb E[t^J\mathbf1_{A_R}]
 \le e^{-n^2x}Z_{n,n}(\pi;w).
\]
Here the first expression uses the Poisson count law and uniformity of the induced permutation at a fixed count. We cancel the common factor and take logarithms. Note that $w>0$ because a one-point cell avoids $\beta$. The proof of Lemma~\ref{lem:poismean} gives $n^{-1}\log \mathcal F_\pi(n^2x)\to2\sqrt{L(\pi)x}$. The normalized logarithm of $Z_{n,n}(\pi;w)$ converges to $p_\pi(w)$, giving \eqref{eq:inflation}.
\end{proof}

Using the upper bound of Proposition~\ref{prop:bridge} at $w=\mathcal{A}_\beta(x)+t\mathcal{B}_\beta(x)$ and dividing by $2c_\pi\sqrt{x}$, we obtain an upper bound for $\sqrt{L(\pi)}/c_\pi$ in terms of $c_\sigma/c_\pi$ and the sequence $|\Av_j(\beta)|$, without computing the pressure of the forbidden pattern. Squaring gives the corresponding quadratic comparison. For nonuniform blocks, choose a permutation $\gamma$ of length at least two containing every block (for instance, their direct sum). If $\pi$ is contained in the nonuniform inflation, it is also contained in the uniform inflation with block $\gamma$. The same bound therefore applies with $\beta=\gamma$.

\section{Further questions}\label{sec:optimal}

Theorem~\ref{thm:main} leaves open whether $C_*<2$. By Corollary~\ref{cor:separatorlimits}, it suffices to consider patterns without an internal singleton summand in either orientation. For such patterns, a bound on the auxiliary extremal densities $c_{\pi,r}$ in terms of $c_\pi$ could lead to a sharper comparison through Theorem~\ref{thm:multi}. More generally, we would like to identify restrictions on the joint distribution of the cell counts under avoidance that are not captured by the individual occupancy estimates of Section~\ref{sec:poisson}.

The pressure also raises questions about particular patterns. For instance, the additive identity does not apply to $1324$. The decomposition along its decreasing pair gives
\[
 p_{1324}(w)\le 2p_{123}(w),\qquad w>0.
\]
As shown following Proposition~\ref{prop:two-entry-glue}, the inequality is strict for sufficiently small $w$, although the two sides have the same leading term as $w\to\infty$. Determining $p_{1324}(w)$, or obtaining more precise bounds on it, would provide information about both the Stanley--Wilf limit and the enumeration of near-extremal matrices for this pattern.

Finally, Theorem~\ref{thm:near-extremal} gives the exponential growth rate of matrices with a vanishing relative shortfall from the asymptotic extremal bound, with the limit in matrix size taken first. It is natural to ask whether the same rate is obtained by counting exact extremizers. More precisely, under what conditions on $\pi$ does
\[
 \lim_{n\to\infty}\frac{1}{n}\log
 \bigl|\{M\in\M_{n,n}(\pi)\mid |M|=f_\pi(n)\}\bigr|
 =\lim_{w\to\infty}\bigl(p_\pi(w)-c_\pi\log w\bigr)
\]
hold, with the limit on the left existing? The distinction between the two counts is relevant even when the extremal function itself is known exactly.

\appendix
\section{Coupling for ordered cells}\label{sec:coupling}
\begin{proof}[Proof of Lemma~\ref{lem:ordered}]
Fix the $r$ selected cells and the order of Lemma~\ref{lem:ordered}. Write $E$ for the event that all selected cells are nonempty and satisfy the prescribed order. Number the cells from $1$ to $r$ in that order. For positive cell counts $(a_1,\ldots,a_r)$ of sum $s$, the common coordinates have a uniformly random order of the cell labels, with $s!/\prod_i a_i!$ possible label sequences. Exactly one sequence satisfies the order restriction. Its probability given the counts is therefore $\prod_i a_i!/s!$. Multiplication by their joint Poisson probability leaves $e^{-rx}x^s/s!$. There are $\binom{s-1}{r-1}$ positive count profiles with this sum, obtained by placing $r-1$ separators in the $s-1$ gaps between $s$ units. Thus, conditional on $E$, the probability of total count $s$ is $\binom{s-1}{r-1}x^s/(s!\mathcal Q_r(x))$ for $s\ge r$, and the mean total count is $x\mathcal Q_r'(x)/\mathcal Q_r(x)$.

We now show that further conditioning on an event decreasing under inclusion cannot increase the mean. Conditional on $E$ and a total of $s\ge r$ points in the selected cells, all positive count profiles $(a_1,\ldots,a_r)$ are equally likely. Conditional on a profile, the common coordinates are the order statistics of $s$ independent uniform draws; the other coordinates are independent uniforms in their respective cell intervals.

To couple configurations of sizes $s$ and $s+1$, we draw one more uniform common coordinate, independently of the old configuration, and let $\kappa\in\{0,\ldots,s\}$ be the number of old coordinates below it. The gap $\kappa$ is uniform and independent of the enlarged order statistics: the old coordinates have the law of a sorted independent uniform sample, and the new coordinate has a uniform rank in the enlarged sample by exchangeability. We number the old points from $0$ to $s-1$ in their common-coordinate order and independently draw $u$ uniformly from $\{0,\ldots,s-1\}$ and assign the new point to the cell of the old point with index
\[
 j:=\begin{cases} \kappa,& \kappa\le u,\\ \kappa-1,&u<\kappa.\end{cases}
\]
At an internal gap both adjacent points lie in the same cell. At a boundary after $s_i:=a_1+\cdots+a_i$ old points, the rule selects cell $i$ exactly when $u<s_i$; at either end it selects the only adjacent cell. The map $(\kappa,u)\mapsto(j,\ell)$, with $\ell:=u+1$ if $\kappa\le u$ and $\ell:=u$ otherwise, is a bijection onto $\{0,\ldots,s-1\}\times\{0,\ldots,s\}$. Indeed, its inverse is $(\kappa,u)=(j,\ell-1)$ when $\ell>j$ and $(\kappa,u)=(j+1,\ell)$ when $\ell\le j$. Thus $j$ is uniform among the old points, and the probability of increasing the $i$th part is $a_i/s$.

For any positive composition $(b_1,\ldots,b_r)$ of $s+1$, we sum over the predecessors obtained by subtracting one from a part of size at least two. This gives probability
\[
 \frac{1}{\binom{s-1}{r-1}}\sum_{i:b_i\ge2}\frac{b_i-1}{s}
 =\frac{1}{\binom s{r-1}}.
\]
The equality uses $\sum_i(b_i-1)=s+1-r$ and shows that the new profile is again uniform among positive compositions. The old profile is independent of the ordered common coordinates and of the new uniform draw. Conditional on the old profile, each old remaining coordinate is uniform in its assigned cell interval, independently of all the common coordinates. The insertion rank $\kappa$ of the new common coordinate is independent of the enlarged order statistics by exchangeability. Moreover, the old profile and the auxiliary index $u$ are independent of the joint sample of common coordinates. Consequently the new profile, a function only of the old profile, $\kappa$ and $u$, is independent of the enlarged order statistics. We draw the remaining coordinate independently and uniformly in the chosen cell, leaving all old points unchanged. The choice does not depend on the remaining coordinates. Given the old profile, the insertion rank and the new profile, the remaining coordinates in their new order are independent uniforms on their prescribed cell intervals. This product law depends only on the new profile, so it remains valid after averaging over the old profile and insertion rank. We have therefore coupled the two conditional configurations so that the one with $s+1$ points contains the one with $s$ points. We use the same independent exterior process in both configurations; conditioning on the total count and the order within the selected cells does not change its law. Given $E$, the probability of any event decreasing under inclusion is therefore nonincreasing as a function of the total count in the selected cells. The covariance argument in Lemma~\ref{lem:occupancy}, now with the total count conditional on $E$ in place of the zero-truncated Poisson variable, gives the mean bound $x\mathcal Q_r'(x)/\mathcal Q_r(x)=r m_r(x)$.

Finally, termwise integration gives
\[
 \mathcal Q_r(x)=\frac{x^r}{(r-1)!}\int_0^1 t^{r-1}e^{xt}\,dt,
 \qquad
 m_r(x)=1+\frac{x}{r}\frac{\int_0^1t^re^{xt}\,dt}{\int_0^1t^{r-1}e^{xt}\,dt}.
\]
The density $rt^{r-1}$ on $(0,1)$ has mean $r/(r+1)$. Tilting this density by the increasing weight $e^{xt}$ raises its mean strictly above $r/(r+1)$. The strict increase follows from the strictly positive covariance of $t$ and $e^{xt}$ under the nondegenerate density $rt^{r-1}$ for $x>0$. The tilted distribution is supported on $(0,1)$ up to null sets, so its mean is also strictly less than $1$. These two bounds give the stated estimates for $m_r$, and the upper bound for $m_{r+1}$ is the lower bound for $m_r$.
\end{proof}

\end{document}